\documentclass[11pt,letterpaper]{article}
\usepackage[T1]{fontenc}
\usepackage{lmodern}
\usepackage[textwidth=6.4in,textheight=8.5in]{geometry}
\usepackage{amsmath,amssymb,amsthm}
\usepackage{tikz}
\usepackage[numbers]{natbib}
\usepackage[colorlinks,linkcolor=blue,citecolor=blue,urlcolor=blue]{hyperref}
\allowdisplaybreaks[3]
\numberwithin{equation}{section}
\newtheorem{theorem}{Theorem}[section]
\newtheorem{proposition}[theorem]{Proposition}
\newtheorem{lemma}[theorem]{Lemma}
\newtheorem{corollary}[theorem]{Corollary}
\newtheorem{example}[theorem]{Example}
\theoremstyle{definition}
\newtheorem{definition}[theorem]{Definition}
\theoremstyle{plain}
\newtheorem{remark}[theorem]{Remark}
\newcommand{\R}{\mathbb R}
\newcommand{\E}{\mathbb E}
\newcommand{\Pc}{\mathcal P}
\newcommand{\Wc}{\mathcal W}
\newcommand{\cv}{\le_{\rm c}}
\newcommand{\id}{\mathrm{id}}
\newcommand{\lc}{\mathrm{lc}}
\newcommand{\rc}{\mathrm{rc}}
\DeclareMathOperator{\supp}{supp}
\DeclareMathOperator{\conv}{conv}
\DeclareMathOperator{\Law}{Law}

\title{A Coupled Brenier--Strassen Theorem\\ for Martingale Transport with Price Impact}
\author{%
  Erhan Bayraktar\thanks{{\small University of Michigan,
    Department of Mathematics (\mbox{erhan@umich.edu}).}}%
  \qquad \
  Shuoqing Deng\thanks{{\small The Hong Kong University of Science and Technology,
    Department of Mathematics (\mbox{masdeng@ust.hk}).}}%
  \qquad \
  Daxin Huang\thanks{{\small The Hong Kong University of Science and Technology,
    Department of Mathematics (\mbox{dhuangax@connect.ust.hk}).}}%
  \qquad  \ 
  Dominykas Norgilas\thanks{{\small North Carolina State University,
    Department of Mathematics (\mbox{dnorgil@ncsu.edu}).}}%
}
\date{}
\begin{document}
\maketitle

\begin{abstract}
We construct optimal couplings and superhedging strategies for the one-period price-impact martingale optimal transport (PIMOT) problem introduced in \cite{PIMOTI}. In this problem, the martingale constraint is replaced by a penalty on the deviation from martingality. For sufficiently small impact, we establish a Brenier–Strassen type theorem in the spirit of Gozlan and Juillet \cite{GJ18}, whereby every optimal coupling decomposes into a monotone transport to an intermediate law followed by a martingale coupling. Unlike in \cite{GJ18}, the two optimization problems are coupled: the transport step determines the payoff of the martingale step, whose value in turn affects the choice of the intermediate law. Under additional regularity and dispersion assumptions and the martingale Spence–Mirrlees condition, we characterize the optimal coupling and an optimal superhedge by a coupled system of ordinary differential equations, extending the construction of Henry-Labordère and Touzi \cite{HT16}. Our main tool is an exchange inequality, which can be interpreted as a monotonicity principle for an adjusted payoff.
\end{abstract}


\vspace{0.2 cm}


\section{Introduction}

In martingale optimal transport (MOT), introduced in \cite{BHP13} and \cite{GHLT14} for model-independent pricing, the superhedging price of a claim $\Phi(X,Y)$ on the prices $X$ and $Y$ of an asset at two dates is the supremum of its expected payoff over the martingale couplings of their laws $\mu_0$ and $\mu_1$. In \cite{PIMOTI}, we introduce a quadratic temporary impact cost to the trades of assets and show that the superhedging price becomes
\begin{equation}\label{eq:intro-problem}
 P_K(\Phi)=\sup_{\gamma\in\Pi(\mu_0,\mu_1)} \left\{\int\Phi d\gamma-\frac1{2K}\int\bigl(\E_\gamma[Y\mid X=x]-x\bigr)^2 \mu_0(dx)\right\},
\end{equation}
where $\Pi(\mu_0,\mu_1)$ is the set of all couplings and $K>0$ is the sum of the impact coefficients at the two dates. The strict martingale constraint of MOT is thus replaced by a penalty on the deviation from martingality, and this penalty becomes stronger as $K$ decreases. For marginals in convex order, it is shown in \cite{PIMOTI} that the value of \eqref{eq:intro-problem} decreases to the MOT value as $K\downarrow0$ and increases to the optimal transport value as $K\to\infty$.

On the real line, both limiting problems have explicit solutions for large classes of payoffs, characterized by the monotonicity of the support of the optimal coupling. Under the Spence--Mirrlees condition $\Phi_{xy}>0$, the optimal transport problem is solved by the monotone coupling. Under the martingale Spence--Mirrlees condition $\Phi_{xyy}>0$, the MOT problem is solved by the left-curtain coupling of Beiglb\"ock and Juillet in \cite{BJ16}, which Henry-Labord\`ere and Touzi construct together with an optimal superhedge in \cite{HT16}. For related results and constructions, see \cite{BHT17,HN19,HN22}. The present paper continues the study of \cite{PIMOTI} between these two limits. Our aim is to construct the optimal couplings and the optimal superhedging strategies of \eqref{eq:intro-problem} for fixed $K>0$.

Our companion paper \cite{PIMOTI} shows that \eqref{eq:intro-problem} is a weak optimal transport problem in the sense of \cite{GRST17} and that all optimal couplings $\gamma$ have the same conditional mean $m_K(X)=\E_\gamma[Y\mid X]$. The law $\zeta_K$ of $m_K(X)$, which we refer as the intermediate law, solves an equivalent maximization over the laws dominated by $\mu_1$ in convex order. These results suggest a construction in \textit{two steps}, a transport of $X$ to $m_K(X)$ followed by a martingale coupling of $\zeta_K$ and $\mu_1$. For $\Phi=0$, such a construction is the content of the Brenier--Strassen theorem of Gozlan and Juillet in \cite{GJ18}, where $\zeta_K$ is the Wasserstein projection of $\mu_0$ onto these laws and the martingale coupling can be chosen arbitrarily. In \cite{BPRS25}, the cost depends on the initial price only through its displacement from the barycenter of the conditional law, and for each intermediate law the two steps are optimized independently. The payoff in \eqref{eq:intro-problem} depends on the initial price directly; consequently, the martingale coupling cannot be chosen arbitrarily and the two-step optimizations \textit{are coupled}.

Our basic tool is an inequality on the support of the optimal couplings. Since the penalty is quadratic, every optimal superhedge holds the position $h_K:=(m_K-\id)/K$ in the asset, which is proportional to the conditional drift. By Proposition~\ref{prop:foc}, all optimal couplings are concentrated on a set $\Gamma$ such that, for all $(x,y),(x',z)\in\Gamma$,
$$\bigl(h_K(x')-h_K(x)\bigr)(y-z)\ge\Phi(x',y)-\Phi(x',z)-\Phi(x,y)+\Phi(x,z).$$
We call it the exchange inequality, since the right-hand side is the change of the payoff when the two points exchange their terminal prices. It is the cyclical monotonicity of optimal transport for two points, written for the payoff $\Phi(x,y)-h_K(x)y$, and a first-order form of the monotonicity principle for weak transport in \cite{BBP19,BP22}. Under conditions of Spence--Mirrlees type, this inequality implies that the transport is monotone and that the support is left-monotone, as in the two limiting problems. The explicit construction of the optimal coupling and of an optimal superhedge is also derived from this inequality.

In the classical constructions, the transport, the martingale coupling and the superhedging strategies are obtained from the marginals in successive steps. For \eqref{eq:intro-problem}, each step is still a classical problem, but the steps are coupled through the intermediate law and must be solved together. Theorem~\ref{cor:factor} is a Brenier--Strassen theorem for general payoffs, by which every optimal coupling is a monotone transport to the intermediate law followed by a martingale coupling. The martingale coupling solves an MOT problem whose payoff is not $\Phi$ but an average of $\Phi$ determined by the transport. The martingale Spence--Mirrlees condition is imposed on $\Phi$, whereas this payoff changes with the intermediate law and need not be differentiable. Theorem~\ref{thm:curtain} shows that the left-curtain coupling solves this problem, whatever the intermediate law, and that the optimal coupling is unique. Once the intermediate law is known, it is determined by the left-curtain coupling of this law and $\mu_1$.

The intermediate law itself cannot be obtained in a separate step, and this is where the steps are coupled. It balances the transport cost against the value of the MOT problem, and it is the law of $X+Kh_K(X)$, where $h_K$ is the position of the optimal superhedge. In the construction of Henry-Labord\`ere and Touzi in \cite{HT16}, the marginals determine the left-curtain coupling, and the superhedge is computed from it afterwards. Here the left-curtain coupling starts from the intermediate law, and its equations contain the position, which is itself computed from the coupling. Under a dispersion assumption, Theorem~\ref{thm:dispersion} therefore characterizes both by a coupled system of equations, and for every $K>0$ a solution of this system yields the optimal coupling and an optimal superhedge together.

\textbf{Organization of the paper.} Section~\ref{sec:problem} recalls the price-impact problem from \cite{PIMOTI} and and proves the exchange inequality. Section~\ref{sec:mean} establishes the reduction to MOT, compares the interaction between the two steps with barycentric and relaxed weak martingale transport and studies the dynamic formulation. Section~\ref{sec:sm} describes the optimal couplings under the martingale Spence--Mirrlees condition. In Section~\ref{sec:ht}, we derive the coupled system of equations for the two graphs and the optimal position, which determines the intermediate law, and illustrate it with examples. The proofs are collected in Section~\ref{sec:proofs}.

\subsection{Notation}\label{subsec:notation}

For a closed set $A\subseteq\R^k$, we write $\Pc(A)$ for the set of Borel probability measures on $A$ and $\Pc_p(A)$ for those with finite $p$-th moment. The support of $\nu$ is $\supp\nu$, the Dirac measure at $x$ is $\delta_x$, and $f_\#\nu$ is the image of $\nu$ under a Borel map $f$. For $\nu_0,\nu_1\in\Pc(\R)$, $\Pi(\nu_0,\nu_1)$ is the set of couplings, that is, of probability measures on $\R^2$ with marginals $\nu_0$ and $\nu_1$, and $\Wc_p$ denotes the $p$-Wasserstein distance. We write $(X,Y)$ for the coordinates on $\R^2$ and disintegrate a coupling as $\gamma(dx,dy)=\nu_0(dx)\gamma_x(dy)$. The set of martingale couplings, for which $\int y \gamma_x(dy)=x$ for $\nu_0$-a.e.\ $x$, is $\mathcal M(\nu_0,\nu_1)$. For two finite measures of equal mass on $\R$ with finite first moments, $\nu\cv\nu'$ means that $\int\psi d\nu\le\int\psi d\nu'$ for every convex function $\psi:\R\to\R$. For a probability law $\rho$ on $\R$ with distribution function $F_\rho$, we use the left-continuous quantile function $G_\rho(s):=\inf\{z\in\R:F_\rho(z)\ge s\}$, $0<s<1$.

We write $\id$ for the identity map on $\R$ and use subscripts on $\Phi$ to denote partial derivatives. A continuous function $f$ on $A$ belongs to $C_b(A)$ if it is bounded and to $C_1(A)$ if it has at most linear growth, that is, $|f(x)|\le C(1+|x|)$ for some $C<\infty$.

\section{The one-period problem}\label{sec:problem}

\subsection{Setting and duality}\label{subsec:setting}

We work in the market of \cite{PIMOTI} with one asset and two fixing dates, and assume that $\Phi\in C_1(\R^2)$ and $\mu_0,\mu_1\in\Pc_2(\R)$. The laws $\mu_0$ and $\mu_1$ are determined by the call prices for the two maturities. A position of $h(x)$ shares opened at price $x$ and closed at price $y$ earns $h(x)(y-x)-Kh(x)^2/2$.

A semi-static superhedge of $\Phi$ combines such a position with static payoffs $\varphi(X)$ and $\psi(Y)$. We denote by $\mathcal D_K(\Phi)$ the set of triples $(\varphi,\psi,h)$ with $\varphi,\psi\in C_1(\R)$ and $h\in C_b(\R)$ such that
\begin{equation}\label{eq:hedge}
 \varphi(x)+\psi(y)+h(x)(y-x)-\frac K2 h(x)^2 \ge \Phi(x,y), \quad (x,y)\in\R^2.
\end{equation}
The superhedging price, or dual value, is
$$D_K(\Phi):=\inf_{(\varphi,\psi,h)\in\mathcal D_K(\Phi)} \left\{\int\varphi d\mu_0+\int\psi d\mu_1\right\}.$$

For $\gamma\in\Pi(\mu_0,\mu_1)$, let $m_\gamma(x):=\int y\gamma_x(dy)$ denote the barycenter of the conditional law $\gamma_x$. The function $m_\gamma$ belongs to $L^2(\mu_0)$ by Jensen's inequality. The primal value is
\begin{equation}\label{eq:problem}
 P_K(\Phi):=\sup_{\gamma\in\Pi(\mu_0,\mu_1)}\left\{\int\Phi d\gamma-\frac1{2K}\|m_\gamma-\id\|_{L^2(\mu_0)}^2\right\},
\end{equation}
and a coupling is called \emph{optimal} if it attains the supremum.

\begin{proposition}[{\cite[Sections~2 and~3]{PIMOTI}}]\label{prop:duality}
We have $P_K(\Phi)=D_K(\Phi)$, and the supremum in \eqref{eq:problem}
is attained.
\end{proposition}

The penalty in \eqref{eq:problem} is the largest expected trading gain under $\gamma$. Completing the square in $h$, we have
\begin{equation}\label{eq:penalty} 
\sup_{h\in L^2(\mu_0)}\int\Bigl(h(m_\gamma-\id)-\frac K2h^2\Bigr)d\mu_0=\frac1{2K}\|m_\gamma-\id\|_{L^2(\mu_0)}^2,
\end{equation} 
with the supremum attained at $h_\gamma:=(m_\gamma-\id)/K$. The penalty vanishes if and only if $\gamma$ is a martingale coupling.

\subsection{The intermediate law}\label{subsec:known}

If $\gamma$ and $\pi$ are optimal, the objective in \eqref{eq:problem} at $(\gamma+\pi)/2$ equals
$$P_K(\Phi)+\frac{1}{8K}\|m_\gamma-m_\pi\|_{L^2(\mu_0)}^2.$$
Hence $m_\gamma=m_\pi$ $\mu_0$-a.e. For $\Phi=0$, this common mean transports $\mu_0$ to its Wasserstein projection onto the laws dominated by $\mu_1$ in convex order.

\begin{theorem}[{\cite[Section~3]{PIMOTI}}]\label{thm:structure}
\begin{enumerate}
\item[\textup{(i)}] There is a unique $m_K\in L^2(\mu_0)$ such that $m_\gamma=m_K$ $\mu_0$-a.e.\
for every optimal coupling $\gamma$.

\item[\textup{(ii)}] If $\Phi=0$, then
\begin{equation}\label{eq:projection}
 -2K P_K(0) =\min_{\gamma\in\Pi(\mu_0,\mu_1)}\|m_\gamma - \id\|^2_{L^2(\mu_0)} =\min_{\zeta\cv\mu_1}\Wc_2(\mu_0,\zeta)^2.
\end{equation}
There is a nondecreasing $1$-Lipschitz map $T:\R\to\R$, independent
of $K$, such that $m_K=T$ $\mu_0$-a.e. The unique minimizing law
$\zeta$ in \eqref{eq:projection} is $T_\#\mu_0$. Moreover,
$T=\id$ $\mu_0$-a.e.\ if and only if $\mu_0\cv\mu_1$.
\end{enumerate}
\end{theorem}

Part~\textup{(ii)} is the Brenier--Strassen theorem of Gozlan and Juillet in \cite[Proposition~1.1 and Theorem~1.2]{GJ18}, which is also derived in \cite[Theorem~1.4]{BBP19}. With the zero payoff, \eqref{eq:problem} is quadratic barycentric transport, and $T$ is the optimal transport map from $\mu_0$ to its $\Wc_2$-projection $T_\#\mu_0$ onto the laws dominated by $\mu_1$ in convex order. We call $T$ the \emph{projection map} of $(\mu_0,\mu_1)$ and write
\begin{equation}\label{eq:defect}
 \delta(\mu_0,\mu_1):=\min_{\zeta\cv\mu_1}\Wc_2(\mu_0,\zeta)=\|T-\id\|_{L^2(\mu_0)}
\end{equation}
for the distance from $\mu_0$ to its projection, which vanishes exactly when $\mu_0\cv\mu_1$. We use both notions for other pairs of marginals in $\Pc_2(\R)$ as well. By \eqref{eq:projection}, $-P_K(0)=\delta(\mu_0,\mu_1)^2/(2K)$, which by \cite[Section~3]{PIMOTI} is the supremum of the net cash receipts at inception over semi-static portfolios with nonnegative terminal payoff on every path.

For a general payoff $\Phi$, let $Z:=m_K(X)$ and call its law $\zeta_K:=(m_K)_\#\mu_0$ the \emph{intermediate law}. When $\Phi=0$, this is the projection $T_\#\mu_0$. Under any optimal coupling $\gamma$, we have $\E_\gamma[Y\mid X]=Z$ and hence $\E_\gamma[Y\mid Z]=Z$. The law of $(Z,Y)$ therefore belongs to $\mathcal M(\zeta_K,\mu_1)$ and in particular $\zeta_K\cv\mu_1$.

We call the passage from $X$ to $Z$ the \emph{transport step} and that from $Z$ to $Y$ the \emph{martingale step}. By Theorem~\ref{thm:structure}\textup{(i)}, $h_\gamma$ equals $h_K:=(m_K-\id)/K$ for every optimal coupling $\gamma$, and we call $h_K$ the \emph{optimal position}.

\subsection{Optimality conditions}\label{subsec:foc}

The optimal position $h_K$ is also the position of every optimal semi-static superhedge. Such a superhedge replicates the payoff under every optimal coupling, as noted for MOT in \cite[Section~3]{BHP13}.

\begin{proposition}\label{prop:foc}
\begin{enumerate}
\item[\textup{(i)}] Let $\gamma\in\Pi(\mu_0,\mu_1)$, and let $\varphi\in L^1(\mu_0)$, $\psi\in L^1(\mu_1)$ and $h\in L^2(\mu_0)$ be Borel functions that satisfy \eqref{eq:hedge} on $\supp\mu_0\times\supp\mu_1$. Then
$$\int\varphi d\mu_0+\int\psi d\mu_1\ge\int\Phi d\gamma-\frac1{2K}\|m_\gamma-\id\|_{L^2(\mu_0)}^2,$$
with equality if and only if $h=h_\gamma$ $\mu_0$-a.e.\ and \eqref{eq:hedge} holds with equality $\gamma$-a.e. In this case, $\gamma$ is optimal and $\int\varphi d\mu_0+\int\psi d\mu_1=P_K(\Phi)$.
\item[\textup{(ii)}] There exist a Borel set $\Gamma\subseteq\supp\mu_0\times\supp\mu_1$ and a Borel version of $h_K$ such that $\gamma(\Gamma)=1$ for every optimal coupling $\gamma$ and, for all $(x,y),(x',z)\in\Gamma$,
\begin{equation}\label{eq:exchange}
 \bigl(h_K(x')-h_K(x)\bigr)(y-z) \ge \Phi(x',y)-\Phi(x',z)-\Phi(x,y)+\Phi(x,z).
\end{equation}
\end{enumerate}
\end{proposition}

Part~\textup{(i)} serves to verify the optimality of a coupling by means of a superhedge, as in \cite[Theorem~3.13]{HT16} for the left-curtain coupling in MOT. Part~\textup{(ii)} is the two-point case of classical cyclical monotonicity for the \emph{adjusted payoff} $\Phi_K(x,y):=\Phi(x,y)-h_K(x)y$. In this notation, \eqref{eq:exchange} reads
$$\Phi_K(x,y)+\Phi_K(x',z)\ge\Phi_K(x,z)+\Phi_K(x',y),$$
where the right-hand side is obtained by exchanging the terminal prices of the two points of $\Gamma$, and we call it the \emph{exchange inequality}. In the comparison made for MOT in \cite[Lemma~1.11]{BJ16}, the barycenters are unchanged, and the term $h_K(x)y$ cancels.

In \eqref{eq:problem}, the barycenters are not fixed, and \eqref{eq:exchange} bounds the increment of the position between $x$ and $x'$ in terms of the payoff. Combined with bounds on $\Phi_{xy}$, it controls the increments of $m_K$ in Proposition~\ref{thm:mean}. Under the martingale Spence--Mirrlees condition of Section~\ref{sec:sm}, the exchange inequality implies that $\Gamma$ is left-monotone. The equations for the optimal position in Section~\ref{sec:ht} are derived from it as well.

\begin{remark}\label{rem:weak-monotonicity}
By \cite[Theorem~2.2(b)]{BP22}, the monotonicity condition for weak transport in \cite[Definition~5.1]{BBP19} characterizes optimality in \eqref{eq:problem} without reference to the position. The exchange inequality is its first-order form for two initial prices. By Proposition~\ref{prop:weak-monotonicity}, a single monotone set can be chosen for all optimal couplings.
\end{remark}

\section{The transport step and the reduction to MOT}\label{sec:mean}

In this section, we express $P_K(\Phi)$ for a general payoff as an optimization over the laws $\zeta\cv\mu_1$, as in \eqref{eq:projection} for $\Phi=0$. For $\gamma\in\Pi(\mu_0,\mu_1)$, the penalty in \eqref{eq:problem} depends on the law of $(X,m_\gamma(X))$ and is in general not determined by the law of $m_\gamma(X)$ alone. If $m_K$ is nondecreasing, the law of $(X,m_K(X))$ is determined by the intermediate law $\zeta_K$, and likewise if $m_K$ is nonincreasing.

\subsection{A Brenier--Strassen theorem for general payoffs}\label{subsec:slopes}

For $\Phi=0$, $m_K$ is the nondecreasing $1$-Lipschitz projection map by Theorem~\ref{thm:structure}\textup{(ii)}. For a general payoff, the penalty in \eqref{eq:problem} is a barycentric cost in the terminology of \cite[Section~2]{GRST17}. As noted there, such a cost is dominated by the corresponding transport cost, which follows from Jensen's inequality. Hence every $\gamma\in\Pi(\mu_0,\mu_1)$ satisfies
\begin{equation}\label{eq:transport-K}
 \int\Phi d\gamma-\frac1{2K}\|m_\gamma-\id\|_{L^2(\mu_0)}^2\ge\int\Bigl(\Phi(x,y)-\frac{(y-x)^2}{2K}\Bigr)\gamma(dx,dy),
\end{equation}
with equality if and only if $\gamma$ is a deterministic coupling, that is, $\gamma(dx,dy)=\mu_0(dx)\delta_{m_\gamma(x)}(dy)$.

The right-hand side of \eqref{eq:transport-K} is the objective of a transport problem. The monotone coupling is optimal for such a problem under the Spence--Mirrlees condition, as recalled in \cite[Theorem~2.2]{HT16}, and for the payoff in \eqref{eq:transport-K} this condition reads
\begin{equation}\label{eq:sm-K}
 \Phi_{xy}+\frac1K>0.
\end{equation}
As $K\to\infty$, the penalty in \eqref{eq:problem} vanishes, and \eqref{eq:sm-K} becomes the Spence--Mirrlees condition for the payoff $\Phi$. As $K\downarrow0$, the penalty becomes the martingale constraint of MOT, and \eqref{eq:sm-K} is satisfied by every payoff with bounded $\Phi_{xy}$. We say that the impact is \emph{small} if $1+K\lambda_->0$ for a lower bound $\lambda_-$ of $\Phi_{xy}$, in which case \eqref{eq:sm-K} holds. If $1+K\lambda_+<0$ for an upper bound $\lambda_+$ of $\Phi_{xy}$, then \eqref{eq:sm-K} holds with the inequality reversed, and the transport problem is solved by the anti-monotone coupling, as noted in \cite[Remark~2.3]{HT16}. The next proposition shows that the transport step is nondecreasing in the former case and nonincreasing in the latter.

\begin{proposition}\label{thm:mean}
Suppose that $\Phi_{xy}$ exists and is continuous on $\R^2$, and that there are constants $\lambda_-\le\lambda_+$ such that
$$\lambda_- \le \Phi_{xy}(x,y) \le \lambda_+\quad\text{for all }x\in\conv(\supp\mu_0), y\in\conv(\supp\mu_1).$$
Then $m_K$ has a Lipschitz version on $\supp\mu_0$ such that, for all $x<x'$ in $\supp\mu_0$,
\begin{equation}\label{eq:mean-slopes}
 \min\{0,1+K\lambda_-\}\le\frac{m_K(x')-m_K(x)}{x'-x}\le\max\{0,1+K\lambda_+\}.
\end{equation}
In particular, $m_K$ is nondecreasing if $1+K\lambda_-\ge0$ and nonincreasing if $1+K\lambda_+\le0$.
\end{proposition}

From now on, under the assumptions of Proposition~\ref{thm:mean}, $m_K$ and $h_K$ denote the Lipschitz versions on $\supp\mu_0$.

Let $\gamma$ be an optimal coupling and set $Z=m_K(X)$. By Proposition~\ref{thm:mean}, the law of $(X,Z)$ is the monotone coupling of $\mu_0$ and $\zeta_K$ for small impact and their anti-monotone coupling if $1+K\lambda_+<0$. We refer to the latter as the \emph{anti-monotone case}. By Section~\ref{subsec:known}, the law of $(Z,Y)$ is a martingale coupling of $\zeta_K$ and $\mu_1$. The composition of the two couplings is $\gamma$ if and only if $\Law_\gamma(Y\mid X)=\Law_\gamma(Y\mid Z)$. This identity holds if $m_K$ is injective, but $m_K$ may be constant on an interval even when $\Phi=0$.

To express the price through the two steps, we also vary the intermediate law. For each $\zeta\cv\mu_1$, let $\eta^\zeta$ be the image of the Lebesgue measure on $(0,1)$ under the map
$$s\longmapsto
\begin{cases}
 (G_{\mu_0}(s),G_\zeta(s)), & \text{if }1+K\lambda_->0,\\
 (G_{\mu_0}(s),G_\zeta(1-s)), & \text{if }1+K\lambda_+<0.
\end{cases}$$
The measure $\eta^\zeta$ is the monotone coupling of $\mu_0$ and $\zeta$ in the first case and their anti-monotone coupling in the second, and it may split atoms of $\mu_0$.

\begin{theorem}\label{cor:factor}
Let the assumptions of Proposition~\ref{thm:mean} hold and suppose that either $1+K\lambda_->0$ or $1+K\lambda_+<0$.
\begin{enumerate}
\item[\textup{(i)}] Every optimal coupling $\gamma$ is of the form
\begin{equation}\label{eq:factor}
 \gamma(dx,dy)=\mu_0(dx) \pi_{m_K(x)}(dy)\quad\text{with}\quad \pi\in\mathcal M(\zeta_K,\mu_1).
\end{equation}
\item[\textup{(ii)}] We have
\begin{equation}\label{eq:factor-price}
 P_K(\Phi)=\max_{\zeta\cv\mu_1}\left\{\sup_{\pi\in\mathcal M(\zeta,\mu_1)}
 \int\Phi(x,y) \eta^\zeta(dx,dz) \pi_z(dy)
 -\frac1{2K}\int(z-x)^2 \eta^\zeta(dx,dz)\right\},
\end{equation}
and $\zeta_K$ is the unique maximizing law. For $\zeta=\zeta_K$, a coupling $\pi$ attains the inner supremum if and only if $\mu_0(dx)\pi_{m_K(x)}(dy)$ is an optimal coupling.
\end{enumerate}
\end{theorem}

Part~\textup{(i)} means that $\gamma_x=\gamma_{x'}$ whenever $m_K(x)=m_K(x')$, and it follows from the exchange inequality. For each $\zeta\cv\mu_1$, let $\mathcal V_\Phi(\zeta)$ denote the inner supremum in \eqref{eq:factor-price}. For small impact, the last integral in \eqref{eq:factor-price} is $\Wc_2(\mu_0,\zeta)^2$. By Theorem~\ref{thm:structure}\textup{(ii)} and part~\textup{(ii)}, the projection $T_\#\mu_0$ and the intermediate law $\zeta_K$ then satisfy
$$\begin{aligned}
 T_\#\mu_0&=\arg\min_{\zeta\cv\mu_1}\Wc_2(\mu_0,\zeta)^2,\\
 \zeta_K&=\arg\min_{\zeta\cv\mu_1}\bigl\{\Wc_2(\mu_0,\zeta)^2-2K \mathcal V_\Phi(\zeta)\bigr\},
\end{aligned}$$
where both minimizers are unique. The martingale step enters the first problem only through the constraint $\zeta\cv\mu_1$, and the second also through its value, which does not depend on $K$. If $\zeta_K\ne T_\#\mu_0$, the transport to $\zeta_K$ is more costly than the projection, and $\mathcal V_\Phi(\zeta_K)>\mathcal V_\Phi(T_\#\mu_0)$. In particular, if $\mu_0\cv\mu_1$ and $\zeta_K\ne\mu_0$, a positive transport cost is incurred for a larger value of the martingale step.

For $\Phi=0$, we have $\mathcal V_\Phi=0$ and the two problems coincide. With $\lambda_-=\lambda_+=0$, Proposition~\ref{thm:mean} and part~\textup{(i)} then recover the Brenier--Strassen theorem of \cite[Theorem~1.2]{GJ18} on the real line. In the anti-monotone case, the characterization of $\zeta_K$ holds with $\Wc_2(\mu_0,\zeta)^2$ replaced by the quadratic transport cost of the anti-monotone coupling of $\mu_0$ and $\zeta$.

In \cite[Theorem~3.2(ii)]{PIMOTI}, $P_K(\Phi)$ is written for every $K>0$ as a maximum over $\zeta\cv\mu_1$, and for each $\zeta$ the inner maximum is taken over all laws of $(X,Z,Y)$ with marginals $\mu_0$, $\zeta$ and $\mu_1$ and $\E[Y\mid X,Z]=Z$. The coupling of $X$ and $Z$ and the conditional law of $Y$ given $(X,Z)$ are optimized jointly in this inner problem, and the two steps are not separated. Under the assumptions of Theorem~\ref{cor:factor}, it is enough to admit, for each $\zeta$, the laws with $(X,Z)$ distributed as $\eta^\zeta$ and $\Law(Y\mid X,Z)=\Law(Y\mid Z)$. The transport step is then fixed by $\zeta$, only the martingale coupling of $\zeta$ and $\mu_1$ remains to be optimized, and the inner problem is the MOT problem with value $\mathcal V_\Phi(\zeta)$.

\begin{example}\label{ex:sharp}
The monotonicity of $m_K$ alone does not suffice for the decomposition in \eqref{eq:factor}. Let $\mu_0$ and $\mu_1$ be the uniform laws on $[0,1]$ and $[-1,1]$, let $K>0$, and let $\Phi(x,y)=xy^2/2-xy/K$ on $[0,1]\times[-1,1]$. By Proposition~\ref{prop:foc}\textup{(i)} and the inequality $xy^2/2\le x^3/6+|y|^3/3$, the only optimal coupling is
$$\gamma^*_x=\tfrac12\delta_{-x}+\tfrac12\delta_x,\quad\text{with}\quad m_K=0\quad\text{and}\quad \zeta_K=\delta_0.$$
Since $m_K$ is constant, the only coupling of the form \eqref{eq:factor} is the product $\mu_0\otimes\mu_1$, which is not optimal. Here $1+K\Phi_{xy}(x,y)=Ky$ ranges over $[-K,K]$, and $K>0$ is arbitrary. Hence the conditions of Theorem~\ref{cor:factor} cannot be relaxed to $1+K\lambda_->-\varepsilon$ or $1+K\lambda_+<\varepsilon$ for any $\varepsilon>0$.
\end{example}

\subsection{The barycentric case}\label{subsec:affine}

In Example~\ref{ex:sharp}, two couplings $\gamma$ with $m_\gamma=m_K$ have different expected payoffs, and only one of them is optimal. We now consider payoffs whose expectation depends on $\gamma$ only through $m_\gamma$, as does the penalty in \eqref{eq:problem}. This is the case for the payoffs
\begin{equation}\label{eq:affine-payoff}
 \Phi(x,y)=f(x)+g(y)+\theta(x)y\quad\text{with}\quad f,g\in C_1(\R)\quad\text{and}\quad \theta\in C_b(\R),
\end{equation}
because $\int\theta(x)y \gamma(dx,dy)=\int\theta m_\gamma d\mu_0$. Completing the square shows that an optimal coupling then minimizes $\|m_\gamma-s_K\|_{L^2(\mu_0)}$, where $s_K:=\id+K\theta$. For $\theta=0$, this is the projection problem in \eqref{eq:projection}.

\begin{proposition}\label{prop:affine}
Let $\Phi$ be of the form \eqref{eq:affine-payoff}, let $\alpha_K:=(s_K)_\#\mu_0$, and let $T_K$ be the projection map of $(\alpha_K,\mu_1)$.
\begin{enumerate}
\item[\textup{(i)}] We have $m_K=T_K\circ s_K$, and $m_K=s_K$ if and only if $\alpha_K\cv\mu_1$. A coupling $\gamma\in\Pi(\mu_0,\mu_1)$ is optimal if and only if $m_\gamma=m_K$. In particular, $\mu_0(dx) \pi_{m_K(x)}(dy)$ is optimal for every $\pi\in\mathcal M(\zeta_K,\mu_1)$.
\item[\textup{(ii)}] The price is
\begin{equation}\label{eq:affine-price}
 P_K(\Phi)=\int\Bigl(f+\theta \id+\frac K2 \theta^2\Bigr)d\mu_0+\int g d\mu_1-\frac{\delta(\alpha_K,\mu_1)^2}{2K}.
\end{equation}
\end{enumerate}
\end{proposition}

In $m_K=T_K\circ s_K$, the payoff enters through $s_K$, whose derivative is $1+K\theta'$ if $\theta$ is differentiable, and the constraint enters through the nondecreasing $1$-Lipschitz map $T_K$. If $\alpha_K\cv\mu_1$ and $\theta'$ is constant on $\conv(\supp\mu_0)$, the bound $1+K\theta'$ in \eqref{eq:mean-slopes} is attained with $\lambda_-=\lambda_+=\theta'$. In general, $\zeta_K=(T_K)_\#\alpha_K$ can be computed from the quantile functions of $\alpha_K$ and $\mu_1$ in \cite[Theorem~2.5]{ACJ19}.

The semi-static portfolio $(f+\theta \id+\tfrac K2\theta^2, g, \theta)$ replicates $\Phi$, that is, \eqref{eq:hedge} holds with equality, and by \eqref{eq:affine-price} its cost exceeds $P_K(\Phi)$ by $\delta(\alpha_K,\mu_1)^2/(2K)$. It is therefore the cheapest superhedge if and only if $\alpha_K\cv\mu_1$, whereas in MOT the replicating portfolio of such a payoff always is.

\subsection{The interaction between the transport and martingale steps}\label{subsec:interaction}

For $\Phi=0$, the objective in \eqref{eq:problem} depends on $\gamma$ only through $m_\gamma$, and $\gamma$ is optimal if and only if $m_\gamma=T$. Hence $\mu_0(dx)\pi_{T(x)}(dy)$ is optimal for every $\pi\in\mathcal M(T_\#\mu_0,\mu_1)$, as noted in \cite[Remark~3.4(1)]{GJ18}. Conversely, every optimal coupling is of this form by Theorem~\ref{cor:factor}\textup{(i)}.

For the payoffs \eqref{eq:affine-payoff} and every $K>0$, a coupling $\gamma$ is optimal if and only if $m_\gamma=m_K$ by Proposition~\ref{prop:affine}\textup{(i)}. The coupling $\mu_0(dx)\pi_{m_K(x)}(dy)$ is therefore optimal for every $\pi\in\mathcal M(\zeta_K,\mu_1)$, but an optimal coupling need not be of this form, since $\gamma_x$ and $\gamma_{x'}$ can differ when $m_K(x)=m_K(x')$. Under the assumptions of Theorem~\ref{cor:factor}, the optimal couplings are precisely those of the form \eqref{eq:factor} for which $\pi$ attains the inner supremum in \eqref{eq:factor-price} at $\zeta=\zeta_K$. If $\Phi$ also satisfies the martingale Spence--Mirrlees condition, Theorem~\ref{thm:curtain} solves the inner problem for every $\zeta\cv\mu_1$ and shows that the optimal coupling is unique.

The value of the martingale step also enters the choice of the intermediate law in the relaxed weak martingale transport problem of \cite[Eq.~(5.2)]{BPRS25}, where the two steps are optimized independently for each intermediate law. For a law $p$ with barycenter $z$ and the quadratic penalty $(x-z)^2/(2K)$, the weak transport costs of \cite[Eq.~(5.3)]{BPRS25} and of \eqref{eq:problem} at $(x,p)$ are
$$\frac{(x-z)^2}{2K}+\widehat C(p)\quad\text{and}\quad\frac{(x-z)^2}{2K}-\int\Phi(x,y)p(dy).$$
For the first cost, averaging laws with a common barycenter preserves the penalty and does not increase the expected cost, since $\widehat C$ is convex on each such set of laws. By \cite[Corollary~5.10]{BPRS25}, an optimizer of the relaxed problem can therefore be chosen such that $p$ depends only on $z$, and every optimizer has this property if the convexity is strict.

In \eqref{eq:problem}, the map $p\mapsto\int\Phi(x,y)p(dy)$ is affine for each $x$, but this functional may vary with $x$ even among initial prices whose conditional laws have a common barycenter. For $Z=m_\gamma(X)$, replacing $\Law_\gamma(Y\mid X)$ by $\Law_\gamma(Y\mid Z)$ preserves both marginals and the penalty, yet may lower the expected payoff, as in Example~\ref{ex:sharp}. Under the assumptions of Theorem~\ref{cor:factor}, the exchange inequality implies that the two conditional laws coincide for every optimal coupling $\gamma$.

The law $\eta^\zeta(dx,dz)\pi_z(dy)$ of $(X,Z,Y)$ in \eqref{eq:factor-price} satisfies $\Law(Y\mid X,Z)=\Law(Y\mid Z)$. For each $\zeta\cv\mu_1$, the inner supremum $\mathcal V_\Phi(\zeta)$ is therefore the value of the MOT problem between $\zeta$ and $\mu_1$ with payoff
$$(z,y)\longmapsto\E_{\eta^\zeta}[\Phi(X,y)\mid Z=z],$$
the average of $\Phi(x,y)$ over the initial prices transported to $z$. The transport step thus determines the payoff of the martingale step, whose value in turn enters the choice of the intermediate law.

\subsection{A dynamic formulation and conditional Bass martingales}\label{sec:dynamic}

For $\Phi=0$, the dynamic formulation of \cite[Theorem~1]{GNW26} expresses the quadratic barycentric transport cost in \eqref{eq:projection} as the infimum of $\E\int_0^1\beta_t^2dt$ over the processes with drift $\beta$, initial law $\mu_0$ and terminal law $\mu_1$. For a general payoff, $m_\gamma$ need not determine the expectation of $\Phi$ under the law $\gamma$ of the initial and terminal prices. The next proposition therefore first determines the infimum for fixed $\gamma$.

For $\gamma\in\Pi(\mu_0,\mu_1)$, let $b_\gamma:=m_\gamma-\id=Kh_\gamma$ be the \emph{conditional drift}. We consider processes of the form
\begin{equation}\label{eq:bass-admissible}
 S_t=S_0+\int_0^t\beta_s ds+\int_0^t\sigma_s dW_s, \quad 0\le t\le1,
\end{equation}
on some filtered probability space $(\Omega,\mathcal F,(\mathcal F_t)_{0\le t\le1},\mathbb P)$ that satisfies the usual conditions, where $S_0$ is $\mathcal F_0$-measurable, $W$ is an $(\mathcal F_t)$-Brownian motion, and $\beta$ and $\sigma$ are predictable with $\E\int_0^1(\beta_t^2+\sigma_t^2)dt<\infty$.

\begin{proposition}\label{thm:bass}
\begin{enumerate}
\item[\textup{(i)}] Let $\gamma\in\Pi(\mu_0,\mu_1)$. Every process of the form \eqref{eq:bass-admissible} such that $(S_0,S_1)$ has law $\gamma$ satisfies
\begin{equation}\label{eq:bass-orthogonal}
 \E\int_0^1\beta_t^2 dt=\|b_\gamma\|_{L^2(\mu_0)}^2+\E\int_0^1\bigl|\beta_t-b_\gamma(S_0)\bigr|^2 dt.
\end{equation}
The minimum of the left-hand side over these processes is $\|b_\gamma\|_{L^2(\mu_0)}^2$. It is attained by
\begin{equation}\label{eq:bass-implementation}
\begin{aligned}
 M_t&=\E\bigl[f(S_0,W_1)\mid S_0,(W_s)_{s\le t}\bigr],\\
 S_t&=(1-t)S_0+t m_\gamma(S_0)+(M_t-M_0),
\end{aligned}
\end{equation}
where $S_0$ has law $\mu_0$ and is independent of $W$, and $f$ is a Borel function such that $f(x,\cdot)$ is nondecreasing and carries the standard normal law to $\gamma_x$ for $\mu_0$-a.e.\ $x$. Conditionally on $S_0=x$, the process $M$ is the Bass martingale from $\delta_{m_\gamma(x)}$ to $\gamma_x$.
\item[\textup{(ii)}] We have
\begin{equation}\label{eq:bass-price}
 P_K(\Phi)=\max\left\{\E[\Phi(S_0,S_1)]-\frac1{2K} \E\int_0^1\beta_t^2 dt\right\},
\end{equation}
where the maximum is taken over all processes of the form \eqref{eq:bass-admissible} such that $S_0$ has law $\mu_0$ and $S_1$ has law $\mu_1$. A process attains the maximum if and only if the law of $(S_0,S_1)$ is an optimal coupling for \eqref{eq:problem} and $\beta_t=Kh_K(S_0)$ for almost every $t$, almost surely.
\item[\textup{(iii)}] Suppose that $S$ attains the maximum in \eqref{eq:bass-price}. Then $\E[S_t\mid S_0]=(1-t)S_0+t m_K(S_0)$ for every $t\in[0,1]$. If $m_K$ is nondecreasing, the laws $\eta_t$ of $\E[S_t\mid S_0]$ satisfy
$$\Wc_2(\eta_s,\eta_t)=|t-s|\Wc_2(\mu_0,\zeta_K), \qquad s,t\in[0,1].$$
\end{enumerate}
\end{proposition}

In \eqref{eq:bass-implementation}, the conditional expectation $\E[S_t\mid S_0]$ moves at constant speed from $S_0$ to $m_\gamma(S_0)$, and $M_t-M_0$ is the deviation of $S_t$ from this mean. Given $S_0=x$, the process $M$ is the stretched Brownian motion between $\delta_{m_\gamma(x)}$ and $\gamma_x$ by \cite[Definition~1.8 and Theorem~1.10]{BBHK20}. For the optimal coupling under the assumptions of Proposition~\ref{thm:two-graph}, Remark~\ref{rem:sm-bass} provides $M$ in closed form.

For $\pi\in\mathcal M(\zeta_K,\mu_1)$, let $\gamma$ be the coupling in \eqref{eq:factor}. Since $\gamma_x=\pi_{m_K(x)}$, the map $f(x,\cdot)$ can be chosen to depend on $x$ only through $m_K(x)$, and $(M_0,M_1)=(m_K(S_0),S_1)$ has law $\pi$. The transport step appears as the drift $Kh_K(S_0)$, which does not depend on $\pi$. Under the assumptions of Theorem~\ref{cor:factor}, the process $S$ in \eqref{eq:bass-implementation} attains the maximum in \eqref{eq:bass-price} if and only if $\pi$ attains the inner supremum in \eqref{eq:factor-price} at $\zeta=\zeta_K$.

\section{Optimal couplings under the martingale Spence--Mirrlees condition}\label{sec:sm}

\subsection{The left-curtain and right-curtain couplings}\label{subsec:curtain}

Since $\zeta_K$ is not known in advance, we solve the inner problem in \eqref{eq:factor-price} for every $\zeta\cv\mu_1$. Each $\pi\in\mathcal M(\zeta,\mu_1)$ is the law of $(Z,Y)$ in this problem, and the law of $(X,Y)$ is the composition $\int_{\R}\eta^\zeta(dx,dz)\pi_z(dy)$ of $\eta^\zeta$ with $\pi$. Under the martingale Spence--Mirrlees condition on $\Phi$, the left-curtain coupling solves the inner problem for small impact and the right-curtain coupling does so in the anti-monotone case. In either case, all maximizers induce the same law of $(X,Y)$.

Following \cite[Definition~3.2]{BHT17}, we say that $\Phi$ satisfies the \emph{martingale Spence--Mirrlees condition} if $\Phi_x$ exists and is continuous on $\R^2$ and $y\mapsto\Phi_x(x,y)$ is strictly convex for every $x$. For smooth payoffs, this follows from the condition $\Phi_{xyy}>0$ of \cite[Remark~3.15]{HT16}. It suffices to impose the condition on $\conv(\supp\mu_0)\times\conv(\supp\mu_1)$.

\begin{definition}[{\cite[Definition~1.4]{BJ16}}]\label{def:monotone}
A Borel set $\Gamma\subseteq\R^2$ is \emph{left-monotone} if
$$(x,y_-), (x,y_+), (x',y_0)\in\Gamma, x<x', y_-<y_+\quad\Longrightarrow\quad y_0\notin(y_-,y_+).$$
It is \emph{right-monotone} if the same holds with $x>x'$ in place of $x<x'$. A coupling is left-monotone, respectively right-monotone, if it is concentrated on such a set.
\end{definition}

For $\nu_0\cv\nu_1$, the set $\mathcal M(\nu_0,\nu_1)$ contains exactly one left-monotone coupling by \cite[Theorem~1.5]{BJ16}, the \emph{left-curtain coupling} $\pi^{\lc}(\nu_0,\nu_1)$. By reflection, this set also contains exactly one right-monotone coupling, the \emph{right-curtain coupling} $\pi^{\rc}(\nu_0,\nu_1)$. In the MOT problem between $\nu_0$ and $\nu_1$, every optimizer is left-monotone under the martingale Spence--Mirrlees condition by \cite[Theorem~3.3]{BHT17}, and it is therefore $\pi^{\lc}(\nu_0,\nu_1)$.

As noted in Section~\ref{subsec:interaction}, the payoff of the inner problem is $(z,y)\mapsto\E_{\eta^\zeta}[\Phi(X,y)\mid Z=z]$, whereas the martingale Spence--Mirrlees condition is imposed on $\Phi$. This payoff depends on $\zeta$ and need not be differentiable in $z$, which is assumed in \cite[Theorem~3.3]{BHT17}. For small impact, $\eta^\zeta$ preserves the order of the initial prices, and by the condition on $\Phi$ the difference of this payoff between $z'$ and $z$ is convex in $y$ for $z<z'$. In the anti-monotone case, the order is reversed and the difference is concave.

For Borel payoffs with convex or concave differences, the left-curtain or the right-curtain coupling, respectively, is optimal by \cite[Corollary~9.4]{NS18} under integrability assumptions, and it is the only optimizer if the convexity or concavity is strict. Strictness may fail here, since the payoffs at $z$ and $z'$ coincide when both values receive mass from one atom of $\mu_0$ only, and several martingale couplings may then attain the inner supremum. We use the strict convexity of $y\mapsto\Phi_x(x,y)$ to identify the joint law of $(X,Y)$ common to all maximizers.

We denote by $\Gamma^\zeta$ the composition of $\eta^\zeta$ with $\pi^{\lc}(\zeta,\mu_1)$ if $1+K\lambda_->0$ and with $\pi^{\rc}(\zeta,\mu_1)$ if $1+K\lambda_+<0$.

\begin{theorem}\label{thm:curtain}
Suppose that $\Phi$ satisfies the martingale Spence--Mirrlees condition and that the assumptions of Theorem~\ref{cor:factor} hold.
\begin{enumerate}
\item[\textup{(i)}] For every $\zeta\cv\mu_1$,
$$\mathcal V_\Phi(\zeta)=\int\Phi d\Gamma^\zeta.$$
A coupling $\pi\in\mathcal M(\zeta,\mu_1)$ attains the inner supremum in \eqref{eq:factor-price} if and only if the composition of $\eta^\zeta$ with $\pi$ is $\Gamma^\zeta$.
\item[\textup{(ii)}] We have
\begin{equation}\label{eq:curtain-price}
 P_K(\Phi)=\max_{\zeta\cv\mu_1}\left\{\int\Phi d\Gamma^\zeta
 -\frac1{2K}\int(z-x)^2 \eta^\zeta(dx,dz)\right\},
\end{equation}
and $\zeta_K$ is the unique maximizing law.
\item[\textup{(iii)}] The optimal coupling $\gamma^*$ in \eqref{eq:problem} is unique and equals $\Gamma^{\zeta_K}$, that is,
$$\gamma^*(dx,dy)=\mu_0(dx) \pi_{m_K(x)}(dy)\quad\text{with}\quad
 \pi=\begin{cases}
 \pi^{\lc}(\zeta_K,\mu_1), & \text{if }1+K\lambda_->0,\\
 \pi^{\rc}(\zeta_K,\mu_1), & \text{if }1+K\lambda_+<0.
 \end{cases}$$
\end{enumerate}
\end{theorem}

By part~\textup{(i)}, the two maximizations in \eqref{eq:factor-price} reduce to the single maximization in \eqref{eq:curtain-price}. At $\zeta=\zeta_K$, the identity $Z=m_K(X)$ determines the maximizing martingale coupling uniquely as the law of $(m_K(X),Y)$ under $\gamma^*$. Within each of the two cases, $\Gamma^\zeta$ is determined by $\zeta$ and the two marginals, and $\Phi$ and $K$ therefore affect the optimal coupling only through $\zeta_K$.

\subsection{The shadow representation for arbitrary impact}\label{subsec:shadow}

For arbitrary $K>0$, the function $m_K$ need not be monotone, and its law $\zeta_K$ does not determine the optimal coupling in general, as the two cases of Theorem~\ref{thm:curtain}\textup{(iii)} show. Under the martingale Spence--Mirrlees condition, the optimal coupling is still determined by $m_K$ and the two marginals, because the set $\Gamma$ of Proposition~\ref{prop:foc}\textup{(ii)} is left-monotone for every $K>0$ by Lemma~\ref{lem:gamma-lm}. As in the proof of \cite[Theorem~3.3]{BHT17}, the left-monotonicity follows from the exchange inequality \eqref{eq:exchange}.

For finite measures $\eta$ and $\nu$ on $\R$ such that $\eta\cv\nu'$ for some $\nu'\le\nu$, Lemma~4.6 of \cite{BJ16} provides a smallest such $\nu'$ in convex order, the \emph{shadow} $S^\nu(\eta)$ of $\eta$ in $\nu$. By \cite[Theorem~4.18]{BJ16}, the left-curtain coupling of $\nu_0\cv\nu_1$ is the only coupling $\pi$ of these laws with $\pi((-\infty,t]\times\cdot)=S^{\nu_1}(\nu_0|_{(-\infty,t]})$ for every $t\in\R$. In the price-impact problem, $\nu_0|_{(-\infty,t]}$ is replaced by $(m_K)_\#(\mu_0|_{(-\infty,t]})$.

\begin{proposition}\label{thm:shadow}
Suppose that $\Phi$ satisfies the martingale Spence--Mirrlees condition. Then for every $K>0$ there is a unique optimal coupling $\gamma^*$, and it satisfies
\begin{equation}\label{eq:shadow}
 \gamma^*\bigl((-\infty,t]\times\cdot\bigr)=S^{\mu_1}\bigl((m_K)_\#(\mu_0|_{(-\infty,t]})\bigr)\quad\text{for every } t\in\R.
\end{equation}
\end{proposition}

In \eqref{eq:shadow}, the initial law is restricted before its image under $m_K$ is taken, whereas the left-curtain coupling of $\zeta_K$ and $\mu_1$ involves the restrictions of $\zeta_K$. The proof relies on the characterization of lifted shadow couplings in \cite[Theorem~1.1]{BJ21}, with a separate lift on the quantile interval of each atom of $\mu_0$. If $m_K$ is nondecreasing, the lift $ds\,\delta_{m_K(G_{\mu_0}(s))}(dz)$ of $\zeta_K$ is the quantile lift $ds\,\delta_{G_{\zeta_K}(s)}(dz)$ of \cite[Section~3.4]{HN22}, and the law of $(m_K(X),Y)$ is determined without the bounds on $\Phi_{xy}$ of Theorem~\ref{thm:curtain}.

\begin{proposition}\label{prop:lifted}
Under the assumptions of Proposition~\ref{thm:shadow}, suppose that $m_K$ has a version which is nondecreasing on $\supp\mu_0$. Then the law of $(m_K(X),Y)$ under $\gamma^*$ is the left-curtain coupling $\pi^{\lc}(\zeta_K,\mu_1)$.
\end{proposition}

If $\mu_0$ has no atoms and $m_K$ is nondecreasing on $\supp\mu_0$, $ds\,\delta_{G_{\zeta_K}(s)}(dz)\,\gamma^*_{G_{\mu_0}(s)}(dy)$ is the lifted left-curtain martingale transport plan of $\zeta_K$ and $\mu_1$, which is introduced in \cite{HN19,HN22} for initial laws with atoms. The law $\zeta_K$ has an atom whenever $m_K$ is constant on an interval charged by $\mu_0$, and the conditional laws $\gamma^*_x$ may differ on such an interval, as in Example~\ref{ex:sharp}.

\subsection{Structure of the optimal coupling}\label{subsec:two-graph}

For an initial law without atoms, the left-curtain coupling is concentrated on the graphs of two functions by \cite[Corollary~1.6]{BJ16} and \cite[Proposition~3.4]{BHT17}, which is called a martingale version of Brenier's theorem in \cite{HT16}. For the price-impact problem, the left-monotonicity of $\Gamma$ yields two such functions for every $K>0$.

\begin{proposition}\label{thm:two-graph}
Suppose that $\Phi$ satisfies the martingale Spence--Mirrlees condition and that $\mu_0$ has no atoms. Then there are Borel functions $d,u:\R\to\R$ with $d\le u$ and $q:\R\to[0,1]$ such that
\begin{equation}\label{eq:two-graph}
 \gamma^*(dx,dy)=\mu_0(dx)\bigl[(1-q(x)) \delta_{d(x)}+q(x) \delta_{u(x)}\bigr](dy).
\end{equation}
For $\mu_0$-a.e.\ $x$, either $d(x)=u(x)=m_K(x)$, or
\begin{equation}\label{eq:weights}
 d(x)<m_K(x)<u(x)\quad\text{and}\quad q(x)=\frac{m_K(x)-d(x)}{u(x)-d(x)}.
\end{equation}
Moreover, there is a Borel set $\mathcal X$ with $\mu_0(\mathcal X)=1$ such that, for all $x<x'$ in $\mathcal X$,
\begin{equation}\label{eq:lm-graphs}
 d(x')\notin\bigl(d(x),u(x)\bigr)\quad\text{and}\quad u(x')\notin\bigl(d(x),u(x)\bigr).
\end{equation}
If $m_K$ is nondecreasing on $\mathcal X$, then so is $u$.
\end{proposition}

In MOT, the two functions $T_d$ and $T_u$ satisfy $T_d(x)\le x\le T_u(x)$, and $T_u$ is nondecreasing. Here $d\le m_K\le u$ on $\mathcal X$. If $m_K$ is nondecreasing on $\mathcal X$, then $(d,u)$ satisfies on this set the inequalities in \cite[Definition~3.6]{HN22} with $g=m_K$.

\begin{remark}\label{rem:sm-bass}
Under the assumptions of Proposition~\ref{thm:two-graph}, the Bass martingale in \eqref{eq:bass-implementation} for $\gamma=\gamma^*$ has a closed form, because $\gamma^*_x$ charges at most two points. Let $F$ be the standard normal distribution function. If $0<q(x)<1$, the map in \eqref{eq:bass-implementation} is $f(x,w)=d(x)+\bigl(u(x)-d(x)\bigr)\mathbf 1_{\{w>F^{-1}(1-q(x))\}}$. Hence
$$M_t=d(S_0)+\bigl(u(S_0)-d(S_0)\bigr) F\left(\frac{W_t-F^{-1}(1-q(S_0))}{\sqrt{1-t}}\right), \quad 0\le t<1,$$
on $\{0<q(S_0)<1\}$, and $M_t=m_K(S_0)$ elsewhere.
\end{remark}

For a finite measure $\eta$ on $\R$ with finite first moment, let $P_\eta(k):=\int(k-y)^+ \eta(dy)$, $k\in\R$, be the modified potential of \cite{BHN22}, and let $f^{\rm c}$ denote the convex hull of a function $f$. Since $P_{S^\nu(\eta)}=P_\nu-(P_\nu-P_\eta)^{\rm c}$ by \cite[Theorem~2]{BHN22}, the shadow in \eqref{eq:shadow} can be computed as follows.

\begin{corollary}\label{cor:potential}
Under the assumptions of Proposition~\ref{thm:shadow}, let $\zeta^t:=(m_K)_\#(\mu_0|_{(-\infty,t]})$ and $E_t:=P_{\mu_1}-P_{\zeta^t}$ for $t\in\R$, that is,
$$E_t(k)=P_{\mu_1}(k)-\int_{(-\infty,t]}\bigl(k-m_K(x)\bigr)^+ \mu_0(dx), \quad k\in\R.$$
\begin{enumerate}
\item[\textup{(i)}] For every $t\in\R$,
\begin{equation}\label{eq:potential}
 P_{\gamma^*((-\infty,t]\times\cdot)}=P_{\mu_1}-E_t^{\rm c}.
\end{equation}
\item[\textup{(ii)}] Suppose in addition that $\mu_0$ has no atoms and let $d$ and $u$ be the functions of Proposition~\ref{thm:two-graph}. For $\mu_0$-a.e.\ $t$, we have $E_t=E_t^{\rm c}$ at the points $d(t)$ and $u(t)$, and $E_t^{\rm c}$ is affine on $[d(t),u(t)]$.
\end{enumerate}
\end{corollary}

In \cite[Section~4]{HN22}, the lower and upper functions of the lifted left-curtain martingale transport plan of $\mu$ and $\nu$ are constructed from the points at which $\mathcal E_u=P_\nu-P_{\mu_u}$ agrees with its convex hull, where $\mu_u$ is the image of the Lebesgue measure on $(0,u)$ under $G_\mu$. If $m_K$ is nondecreasing, $E_t$ is this function for $\mu=\zeta_K$, $\nu=\mu_1$ and $u=F_{\mu_0}(t)$.

\begin{example}\label{ex:bands}
We return to Example~\ref{ex:sharp} to illustrate how the shadow representation \eqref{eq:shadow} retains the dependence on the initial price when the decomposition in \eqref{eq:factor} fails. Since $m_K=0$, the measure $(m_K)_\#(\mu_0|_{(-\infty,t]})$ is $t\delta_0$ for $t\in[0,1]$, and its shadow in $\mu_1$ is the restriction of $\mu_1$ to $[-t,t]$. The initial prices in $[0,t]$ are thus sent to $[-t,t]$ for every $t$, whereas every coupling of the form \eqref{eq:factor} has the same conditional law at all initial prices. Proposition~\ref{prop:lifted} also applies, and the lifted left-curtain martingale transport plan of $\delta_0$ and $\mu_1$ has the lower and upper functions $R(s)=d(G_{\mu_0}(s))=-s$ and $S(s)=u(G_{\mu_0}(s))=s$. They solve
$$\mu_1\bigl([R(s),S(s)]\bigr)=s\quad\text{and}\quad \int_{[R(s),S(s)]}y \mu_1(dy)=0\quad\text{for all }s\in(0,1),$$
which are the equations \cite[Eq.~(13)]{HN19} for an initial law concentrated at one point.
\end{example}

\section{The coupled system of equations}\label{sec:ht}

Proposition~\ref{thm:two-graph} shows that the optimal coupling is concentrated on the graphs of two functions $d$ and $u$, and this section characterizes them by a coupled system of equations. For small impact, Theorem~\ref{thm:curtain} solves the martingale step for every intermediate law, and it remains to determine $\zeta_K$. In MOT, these functions solve the differential equations of \cite[Theorem~3.10]{HT16}, which contain the two marginals only and are coupled through the probabilities of the two terminal prices. The position of an optimal superhedge does not enter these equations and is computed by \cite[Eq.~(3.18)]{HT16} once the two functions are known. In the price-impact problem, the martingale step starts from $\zeta_K=(\id+Kh_K)_\#\mu_0$, and the optimal position $h_K$ enters the equations for $d$ and $u$. Since $h_K$ is still computed from $d$ and $u$, the three functions are determined together.

\subsection{The left-curtain coupling for a fixed intermediate law}\label{subsec:dispersion}

Let $I=[a,b]$ and $J=[\ell,r]$ be compact intervals. Throughout this section we make the following assumptions.
\begin{enumerate}
\item[\textup{(a)}] The laws $\mu_0$ and $\mu_1$ are carried by $I$ and $J$ and admit densities $f_0$ and $f_1$. The density $f_0$ is continuous and positive on $I$, and $f_1$ is positive a.e.\ on $J$.
\item[\textup{(b)}] The payoff $\Phi$ satisfies the martingale Spence--Mirrlees condition on $I\times J$, and the derivatives $\Phi_y$ and $\Phi_{xy}$ exist and are continuous on $I\times J$.
\end{enumerate}
Let $\lambda_-$ and $\lambda_+$ be the minimum and maximum of $\Phi_{xy}$ on $I\times J$. Since the proofs of Propositions~\ref{thm:mean} and~\ref{thm:shadow} involve $\Phi$ only on this rectangle, the optimal coupling $\gamma^*$ is unique and $m_K$ and $h_K$ are Lipschitz on $I$ for every $K>0$. Theorems~\ref{cor:factor} and~\ref{thm:curtain} also apply if $1+K\lambda_->0$ or $1+K\lambda_+<0$. We write $F_0$ and $F_1$ for the distribution functions of $\mu_0$ and $\mu_1$.

For a fixed law $\zeta$, we recall the left-curtain coupling of $\zeta$ and $\mu_1$ under the following dispersion assumption. For related formulations, see \cite[Section~3.2]{HN22} and \cite[Assumption~A.3]{BDN23}.

\begin{definition}\label{def:dispersion}
A law $\zeta$ on $\R$ satisfies the \emph{dispersion assumption} with respect to $\mu_1$ if the following two conditions hold.
\begin{enumerate}
\item[\textup{(D1)}] The law $\zeta$ is carried by $J$, has the same mean as $\mu_1$, and has a density $f_\zeta$ that is positive a.e.\ on the convex hull $[\ell_\zeta,r_\zeta]$ of its support.
\item[\textup{(D2)}] There are points $\ell<z^*<\bar z<r$ such that
$$f_\zeta>f_1 \text{ a.e. on }(z^*,\bar z)\quad\text{and}\quad f_1>f_\zeta \text{ a.e. on }(\ell,z^*)\cup(\bar z,r).$$
\end{enumerate}
\end{definition}

Under \textup{(D2)}, the function $F_1-F_\zeta$ is strictly increasing on $[\ell,z^*]$, strictly decreasing on $[z^*,\bar z]$ and strictly increasing on $[\bar z,r]$. Hence $z^*$ is its only local maximizer in $(\ell,r)$. Necessarily $\ell_\zeta\le z^*<\bar z\le r_\zeta$. Equality may hold on either side, and it holds on both sides for $\zeta=\zeta_K$ under the condition of Proposition~\ref{prop:disp-criterion}.

The following lemma specializes the construction of \cite[Section~3.3]{HT16} to a pair $(\zeta,\mu_1)$ satisfying the dispersion assumption.

\begin{lemma}\label{lem:disp-maps}
Let $\mu_1$ be as in \textup{(a)}, and let $\zeta$ satisfy the dispersion assumption with respect to $\mu_1$. Then $\zeta\cv\mu_1$, and there are continuous functions $T_d$ and $T_u$ on $[z^*,r_\zeta]$ with the following properties.
\begin{enumerate}
\item[\textup{(i)}] The function $T_d$ decreases strictly from $T_d(z^*)=z^*$ to $T_d(r_\zeta)=\ell$, the function $T_u$ increases strictly from $T_u(z^*)=z^*$ to $T_u(r_\zeta)=r$, and $T_d(z)<z<T_u(z)$ for $z\in(z^*,r_\zeta)$.
\item[\textup{(ii)}] The left-curtain coupling admits the disintegration $\pi^{\lc}(\zeta,\mu_1)=\zeta(dz) \pi_z(dy)$ with
\begin{equation}\label{eq:disp-kernel}
 \pi_z=\delta_z\quad\text{for }z\le z^*,\qquad \pi_z=(1-p(z)) \delta_{T_d(z)}+p(z) \delta_{T_u(z)}\quad\text{for }z\in(z^*,r_\zeta],
\end{equation}
where $p:=(\id-T_d)/(T_u-T_d)$ on $(z^*,r_\zeta]$.
\item[\textup{(iii)}] For every $z\in[z^*,r_\zeta]$,
\begin{align}
 \int_{T_d(z)}^{z}f_\zeta(t)dt&=\int_{T_d(z)}^{T_u(z)}f_1(t)dt,\label{eq:lc-mass}\\
 \int_{T_d(z)}^{z}t f_\zeta(t)dt&=\int_{T_d(z)}^{T_u(z)}t f_1(t)dt,\label{eq:lc-mean}
\end{align}
and
\begin{equation}\label{eq:lc-ode}
\begin{aligned}
 F_1(T_u(z))&=F_1(z^*)+\int_{z^*}^{z}p(t) f_\zeta(t)dt,\\
 (F_1-F_\zeta)(T_d(z))&=(F_1-F_\zeta)(z^*)-\int_{z^*}^{z}\bigl(1-p(t)\bigr)f_\zeta(t)dt.
\end{aligned}
\end{equation}
\end{enumerate}
\end{lemma}

Equations \eqref{eq:lc-mass} and \eqref{eq:lc-mean} are the mass and mean preservation conditions of \cite[Eqs.~(3.3) and~(3.4)]{HN22}, and \eqref{eq:lc-ode} is the integrated form of the differential equations of \cite{HT16}. The first identity in \eqref{eq:lc-ode} states that $\mu_1$ receives its mass above $z^*$ through $T_u$ alone. Below $z^*$, the mass of $\zeta$ stays in place by \eqref{eq:disp-kernel}, and the second identity describes how $T_d$ supplies the excess of $\mu_1$ over $\zeta$ on $(\ell,z^*)$.

\subsection{The optimal coupling and an optimal superhedge}\label{subsec:disp-main}

Since $\zeta_K=(m_K)_\#\mu_0$ is unknown, we apply Lemma~\ref{lem:disp-maps} to the image of $\mu_0$ under a \emph{candidate} for $m_K$, by which we mean a Lipschitz and strictly increasing function $m$ on $I$ such that $\zeta:=m_\#\mu_0$ satisfies the dispersion assumption with respect to $\mu_1$. For a candidate $m$, let $h:=(m-\id)/K$, and let $T_d$ and $T_u$ be the functions of Lemma~\ref{lem:disp-maps} for the pair $(\zeta,\mu_1)$. Since $[\ell_\zeta,r_\zeta]=[m(a),m(b)]$, there is a unique point $x^*\in[a,b)$ with $m(x^*)=z^*$, which we call the \emph{threshold}.

On $[x^*,b]$, we write the two maps as functions of the initial price,
$$d:=T_d\circ m\quad\text{and}\quad u:=T_u\circ m.$$
By Lemma~\ref{lem:disp-maps}, both functions are continuous, $d$ decreases strictly from $z^*$ to $\ell$, $u$ increases strictly from $z^*$ to $r$, and $d<m<u$ on $(x^*,b)$. With $q:=(m-d)/(u-d)$ on $(x^*,b]$, we define the conditional laws
\begin{equation}\label{eq:disp-coupling}
 \gamma_x:=\delta_{m(x)}\quad\text{for }x\in[a,x^*],\qquad \gamma_x:=(1-q(x)) \delta_{d(x)}+q(x) \delta_{u(x)}\quad\text{for }x\in(x^*,b].
\end{equation}
By \eqref{eq:disp-kernel}, $\gamma_x$ is the conditional law of $\pi^{\lc}(\zeta,\mu_1)$ at $z=m(x)$. Under this coupling, an initial price $x\le x^*$ is moved to $m(x)$ and stays there, whereas an initial price $x\in(x^*,b)$ is moved to $m(x)$ and then split between the two terminal prices $d(x)$ and $u(x)$.

For $x\in(x^*,b]$ with $d(x)\ge m(a)$, exactly one initial price $x_1(x)\in[a,x^*)$ is moved to $d(x)$ and stays there, that is, $m(x_1(x))=d(x)$. If $d(x)<m(a)$, we set $x_1(x):=a$. For every $x\in(x^*,b]$, we then have $m(x_1(x))=\max\{d(x),m(a)\}$, and $F_0(x_1(x))=F_\zeta(d(x))$ is the mass of the initial prices that are moved below $d(x)$.

\begin{theorem}\label{thm:dispersion}
Assume \textup{(a)} and \textup{(b)}.
\begin{enumerate}
\item[\textup{(i)}] Let $1+K\lambda_->0$, and suppose that $\zeta_K$ satisfies the dispersion assumption with respect to $\mu_1$. Then $m_K$ is strictly increasing on $I$ and hence a candidate. For $m=m_K$, the optimal coupling is $\gamma^*(dx,dy)=\mu_0(dx)\gamma_x(dy)$ with the conditional laws \eqref{eq:disp-coupling}. On $(x^*,b]$, the functions $d$ and $u$ satisfy
\begin{align}
 \frac{d}{dx}F_1(u(x))&=q(x)f_0(x),\label{eq:disp-up}\\
 \frac{d}{dx}\Bigl(F_1(d(x))-F_0(x_1(x))\Bigr)&=-(1-q(x))f_0(x),\label{eq:disp-down}\\
\intertext{and the optimal position $h=h_K$ is continuously differentiable and satisfies}
 h'(x)&=\frac{\Phi_x(x,u(x))-\Phi_x(x,d(x))}{u(x)-d(x)},\label{eq:disp-hedge}\\
 h(x)-h(x_1(x))&=\Phi_y(x,d(x))-\Phi_y(x_1(x),d(x))\quad\text{if }d(x)\ge m(a),\label{eq:disp-link}
\end{align}
where $q=(m-d)/(u-d)$, $m \circ x_1=\max\{d,m(a)\}$ and $m=\id+Kh$.
\item[\textup{(ii)}] Let $K>0$ be arbitrary. Equations \eqref{eq:disp-up} and \eqref{eq:disp-down} hold for every candidate $m$. If in addition $h$ is continuously differentiable on $(x^*,b]$ and satisfies \eqref{eq:disp-hedge} and \eqref{eq:disp-link}, then $m=m_K$ and $\mu_0(dx)\gamma_x(dy)$ is the optimal coupling.
\end{enumerate}
\end{theorem}

Under the assumptions of part~\textup{(i)}, $m_K$ is therefore the only candidate whose position satisfies \eqref{eq:disp-hedge} and \eqref{eq:disp-link}. Part~\textup{(ii)} allows us to verify optimality for any $K>0$ without prior knowledge of $\zeta_K$, as in Example~\ref{ex:design}.

Equations \eqref{eq:disp-up} and \eqref{eq:disp-down} are the derivatives in $x$ of the two identities in \eqref{eq:lc-ode} at $z=m(x)$. Equations \eqref{eq:disp-hedge} and \eqref{eq:disp-link} are derived from the exchange inequality \eqref{eq:exchange}. If $d(x)\ge m(a)$, the initial prices $x$ and $x_1(x)$ share the terminal price $d(x)$, and \eqref{eq:disp-link} relates their positions. Since $m_K=\id+Kh_K$, \eqref{eq:disp-hedge} is equivalent to
$$m_K'(x)=\frac1{u(x)-d(x)}\int_{d(x)}^{u(x)}\bigl(1+K\Phi_{xy}(x,t)\bigr)dt,$$
and hence $1+K\lambda_-\le m_K'\le1+K\lambda_+$ on $(x^*,b]$.

In MOT, let $\mu_0$ satisfy the dispersion assumption with respect to $\mu_1$. Then $m=\id$ and $F_0\circ x_1=F_0\circ d$, and \eqref{eq:disp-up} and \eqref{eq:disp-down} are the differential equations of \cite[Theorem~3.10(ii)]{HT16}, which contain the marginals only and start at the maximizer $x^*$ of $F_1-F_0$. The two formulas of \cite[Eq.~(3.18)]{HT16} are \eqref{eq:disp-hedge} and \eqref{eq:disp-link}, and they define the position up to an additive constant once $d$ and $u$ are known. For $K>0$, the position enters \eqref{eq:disp-up} and \eqref{eq:disp-down} through $q=(\id+Kh-d)/(u-d)$ and through $F_0\circ x_1$, which replaces $F_0\circ d$. It also determines the threshold, which by \textup{(D2)} and $F_\zeta\circ m=F_0$ is the unique maximizer on $I$ of
$$x\longmapsto F_1(x+Kh(x))-F_0(x).$$

The four equations are stated on $(x^*,b]$, but \eqref{eq:disp-down} contains the point $x_1(x)$. Its definition involves $m$ on $[a,x^*]$. For small impact, we can recover $x_1(x)$ from $x$, $d(x)$ and $h(x)$ alone. Indeed, if $d(x)\ge m(a)$, substituting $Kh(x_1(x))=d(x)-x_1(x)$ into \eqref{eq:disp-link} shows that $s=x_1(x)$ solves
\begin{equation}\label{eq:disp-x1}
 s+K\Phi_y(s,d(x))=d(x)+K\bigl(\Phi_y(x,d(x))-h(x)\bigr), \quad s\in I.
\end{equation}

\begin{lemma}\label{lem:disp-x1}
Under the assumptions of Theorem~\ref{thm:dispersion}\textup{(i)}, let $m=m_K$ and $x\in(x^*,b]$. Then \eqref{eq:disp-x1} has a solution if and only if $d(x)\ge m(a)$. In this case, the solution is unique and equals $x_1(x)$.
\end{lemma}

Since $q$ contains only $d$, $u$ and $h$, equations \eqref{eq:disp-up}, \eqref{eq:disp-down} and \eqref{eq:disp-hedge} then form a closed system of differential equations for $d$, $u$ and $h$ on $(x^*,b]$. The threshold $x^*$ is an unknown of this system as well. By Lemma~\ref{lem:disp-maps}\textup{(i)}, the graphs of $d$ and $u$ meet at $m(x^*)=z^*$ and reach the endpoints of $J$ at $b$, which yields the boundary values
$$d(x^*)=u(x^*)=x^*+Kh(x^*),\qquad d(b)=\ell,\qquad u(b)=r.$$

Read as an equation for $x$, \eqref{eq:disp-x1} also recovers the position on $[a,x^*)$. For $s\in[a,x^*)$ and $x\in(x^*,b]$, Lemma~\ref{lem:disp-x1} shows that $s$ solves \eqref{eq:disp-x1} if and only if $d(x)=m(s)$. Since $d$ decreases strictly from $z^*$ to $\ell$, there is exactly one such $x$ for each $s$, and then $Kh(s)=d(x)-s$.

\begin{remark}\label{rem:disp-potential}
Equations \eqref{eq:disp-up} and \eqref{eq:disp-down} can also be derived from the modified potentials of Corollary~\ref{cor:potential}. Let $m=m_K$ be a candidate as in Theorem~\ref{thm:dispersion}, fix $x\in(x^*,b]$, and let $E_x=P_{\mu_1}-P_{\zeta^x}$ with $\zeta^x=m_\#(\mu_0|_{[a,x]})$. Since $\zeta^x=\zeta|_{[m(a),m(x)]}$, equations \eqref{eq:lc-mass} and \eqref{eq:lc-mean} at $z=m(x)$ are equivalent to
$$E_x'(d(x))=E_x'(u(x))\quad\text{and}\quad E_x(d(x))+E_x'(d(x))\bigl(u(x)-d(x)\bigr)=E_x(u(x)).$$
In \cite[Section~4]{HN22}, the mass and mean preservation conditions of the left-curtain coupling are written in this form.

By \eqref{eq:potential}, the convex hull $E_x^{\rm c}$ is the modified potential of $\gamma^*((x,b]\times\cdot)$. Since $E_x$, $E_x^{\rm c}$, $d(x)$ and $u(x)$ are continuous in $x$, the conclusion of Corollary~\ref{cor:potential}\textup{(ii)} holds for every $x\in(x^*,b]$, that is, $E_x^{\rm c}$ agrees with $E_x$ at $d(x)$ and $u(x)$ and is affine on $[d(x),u(x)]$. The derivative of $E_x^{\rm c}$ is therefore constant on this interval and equal to the common value of $E_x'$ at the two points. Since $d(s)<d(x)<u(x)<u(s)$ for $s>x$, this value is the mass sent from $(x,b]$ along the graph of $d$, that is,
$$F_1(d(x))-F_0(x_1(x))=F_1(u(x))-F_0(x)=\int_x^b(1-q(s))f_0(s)ds.$$
Equations \eqref{eq:disp-down} and \eqref{eq:disp-up} are the derivatives of these two identities, and the corresponding formula for MOT is derived in \cite[Section~5]{HN22}.
\end{remark}

The functions $d$, $u$, and $h$ also determine the static payoffs of an optimal superhedge, as in \cite[Theorem~3.13]{HT16} for MOT. By Proposition~\ref{prop:foc}\textup{(i)} and continuity, such a superhedge $(\varphi,\psi,h)$ satisfies \eqref{eq:hedge} with equality on the support of $\gamma^*$. If $\psi$ is differentiable at $y\in(\ell,r)$, then $\psi'(y)=\Phi_y(x,y)-h(x)$ for every point $(x,y)$ of the support. For $x\in(x^*,b]$ with $d(x)\ge m(a)$, the support contains the two points $(x,d(x))$ and $(x_1(x),d(x))$, and by \eqref{eq:disp-link} both yield the same derivative.

\begin{proposition}\label{prop:disp-hedge}
Let $m$ be a candidate whose position $h$ is continuously differentiable on $(x^*,b]$ and satisfies \eqref{eq:disp-hedge} and \eqref{eq:disp-link}, as is the case for $m=m_K$ under the assumptions of Theorem~\ref{thm:dispersion}\textup{(i)}. Let $\xi:J\to[x^*,b]$ be defined by $\xi(d(x))=\xi(u(x))=x$ for $x\in[x^*,b]$, and let $\psi_*$ and $\varphi_*$ be defined by $\psi_*(z^*)=0$ and
$$\begin{aligned}
 \psi_*'(y)&=\Phi_y(\xi(y),y)-h(\xi(y)), &y&\in J,\\
 \varphi_*(x)&=\int\bigl(\Phi(x,y)-\psi_*(y)\bigr) \gamma_x(dy)-\frac K2 h(x)^2, &x&\in I.
\end{aligned}$$
Then
\begin{equation}\label{eq:disp-superhedge}
 \varphi_*(x)+\psi_*(y)+h(x)(y-x)-\frac K2 h(x)^2 \ge \Phi(x,y), \quad (x,y)\in I\times J,
\end{equation}
with equality if and only if $y=m(x)$ when $x\le x^*$, and $y\in\{d(x),u(x)\}$ when $x>x^*$. Moreover,
\begin{equation}\label{eq:disp-duality}
 \int\varphi_* d\mu_0+\int\psi_* d\mu_1=P_K(\Phi).
\end{equation}
\end{proposition}

In MOT, these are the functions $\psi_*$ and $\varphi_*$ of \cite[Eqs.~(3.19) and~(3.20)]{HT16}. Extended beyond $I\times J$ as in \cite{PIMOTI}, the triple $(\varphi_*,\psi_*,h)$ is an optimal semi-static superhedge.

\subsection{A condition on the data and examples}\label{subsec:disp-system}

Theorem~\ref{thm:dispersion}\textup{(i)} imposes the dispersion assumption on the unknown law $\zeta_K$. For small impact, it holds whenever the density of $\mu_0$ is sufficiently large compared with that of $\mu_1$.

\begin{proposition}\label{prop:disp-criterion}
Assume \textup{(a)} and \textup{(b)}, and let $1+K\lambda_->0$. If
$$(1+K\lambda_+) f_1<\min_If_0 \text{ a.e. on }J,$$
then $\zeta_K$ satisfies the dispersion assumption with respect to $\mu_1$, with $z^*=m_K(a)$ and $\bar z=m_K(b)$.
\end{proposition}

The threshold is then $x^*=a$, and $d<m_K(a)$ on $(a,b]$. Hence $x_1=a$ and $F_0\circ x_1=0$ in \eqref{eq:disp-down}, and \eqref{eq:disp-link} imposes no condition.

\begin{example}\label{ex:uniform}
We provide an example in which the equations of Theorem~\ref{thm:dispersion} reduce to a single linear equation for $m_K$, from which $d$ and $u$ can be recovered. Let $\mu_0$ and $\mu_1$ be the uniform laws on $I=[-1,1]$ and $J=[-2,2]$, and let $\Phi(x,y)=xy^2/2$ on $I\times J$. Proposition~\ref{prop:disp-criterion} applies for $0<K<1/2$, because $\lambda_\pm=\pm2$. The functions $d$ and $u$ are explicit in terms of $m_K$,
$$d(x)=\frac1{x+1}\int_{-1}^x m_K(s)ds-(x+1),\qquad u(x)=d(x)+2(x+1)\quad\text{for }-1<x\le1,$$
and $m_K$ solves the linear equation
$$(x+1)m_K''(x)+m_K'(x)-Km_K(x)=1\quad\text{for }-1<x<1,\qquad m_K'(1)=1.$$
Indeed, the formulas for $d$ and $u$ are the solution of \eqref{eq:lc-mass} and \eqref{eq:lc-mean} at $z=m_K(x)$. By \eqref{eq:disp-hedge}, the derivative $h_K'$ is the midpoint of $d$ and $u$, that is, $(x+1)h_K'(x)=\int_{-1}^x m_K(s)ds$. The linear equation is the derivative of this identity, and $h_K'(1)=0$ since $m_K$ has mean zero on $I$. The function $m_K$ is its only bounded solution, since the difference $v$ of two bounded solutions satisfies
$$\int_{-1}^1\bigl((x+1)v'(x)^2+Kv(x)^2\bigr)dx=0.$$

In MOT, the left-curtain coupling of $(\mu_0,\mu_1)$ is concentrated on the graphs of $d_0(x)=-(x+3)/2$ and $u_0(x)=(3x+1)/2$, which are the above formulas for $m_K=\id$. Price impact shifts both functions by the same amount,
$$d(x)-d_0(x)=u(x)-u_0(x)=\frac{K}{x+1}\int_{-1}^x h_K(s)ds.$$
The absolute value of this shift is at most $2K$, because $h_K$ has mean zero on $I$ and $|h_K'|\le2$.
\end{example}

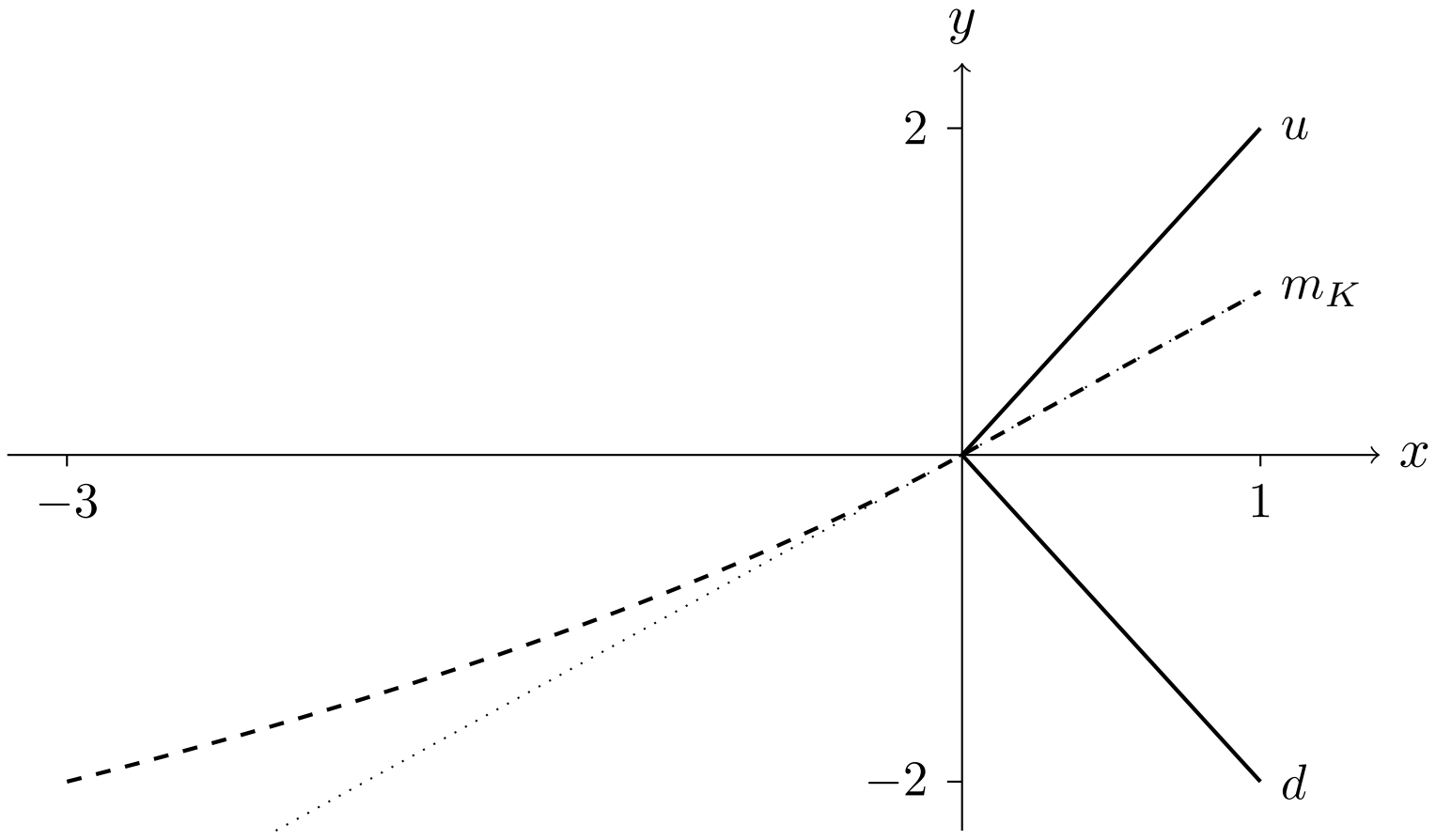
\begin{figure}[ht]
\centering
\begin{tikzpicture}[x=2.1cm,y=1.15cm]
 \draw[->] (-3.2,0) -- (1.4,0) node[right] {$x$};
 \draw[->] (0,-2.3) -- (0,2.4) node[above] {$y$};
 \foreach \x in {-3,1} \draw (\x,0) -- (\x,-0.07) node[below] {\small$\x$};
 \foreach \y in {-2,2} \draw (0,\y) -- (-0.05,\y) node[left] {\small$\y$};
 \draw[dotted] (-2.3,-2.3) -- (1,1);
 \draw[thick] (0,0) -- (1,-2) node[right] {\small$d$};
 \draw[thick] (0,0) -- (1,2) node[right] {\small$u$};
 \draw[thick,dashed] plot[domain=-3:0,samples=40] (\x,{8-\x-sqrt(\x*\x-32*\x+64)}) -- (1,1) node[right] {\small$m_K$};
\end{tikzpicture}
\caption{The two graphs $d$ and $u$ (solid) and $m_K$ (dashed) in Example~\ref{ex:design}.}
\label{fig:design}
\end{figure}

\begin{example}\label{ex:design}
The threshold can also lie in the interior of $I$. Let $K=1/8$ and $\Phi(x,y)=xy^2/2$ on $I\times J$ with $I=[-3,1]$ and $J=[-2,2]$. Let $\mu_0$ be the uniform law on $I$, and let $\mu_1$ be the second marginal of the coupling $\gamma=\mu_0(dx)\gamma_x(dy)$ with
$$\begin{aligned}
 \gamma_x&=\delta_{m(x)}\quad\text{with}\quad m(x)=8-x-\sqrt{x^2-32x+64}, &x&\in[-3,0],\\
 \gamma_x&=\tfrac14\delta_{-2x}+\tfrac34\delta_{2x}, &x&\in(0,1].
\end{aligned}$$
This coupling is optimal. Its transport step moves only the initial prices in $[-3,0)$, and its martingale step splits only those in $(0,1]$, as shown in Figure~\ref{fig:design}.

To verify the assumptions of Theorem~\ref{thm:dispersion}\textup{(ii)}, let $m(x):=x$ for $0<x\le1$. Then $m(x)$ is the barycenter of $\gamma_x$ for every $x\in I$, and $m$ is Lipschitz and strictly increasing. The densities of $\mu_1$ and $\zeta=m_\#\mu_0$ satisfy
$$f_1-f_\zeta=\begin{cases} 1/32 &\text{on }(-2,0),\\ -5/32 &\text{on }(0,1),\\ 3/32 &\text{on }(1,2),\end{cases}$$
which is \textup{(D2)} with $z^*=0$ and $\bar z=1$, and the threshold is $x^*=0$. By left-monotonicity, the image of $\gamma$ under $(x,y)\mapsto(m(x),y)$ is the left-curtain coupling of $\zeta$ and $\mu_1$, with $d(x)=-2x$ and $u(x)=2x$. Both sides of \eqref{eq:disp-hedge} vanish, because $h=0$ on $[0,1]$ and $\Phi_x(x,y)=y^2/2$. For $s=x_1(x)$ we have $m(s)=-2x$, and \eqref{eq:disp-link} becomes the quadratic equation
$$m(s)^2-2(8-s)m(s)+16s=0,$$
whose smaller root is the function $m$ on $[-3,0]$. The static payoff in Proposition~\ref{prop:disp-hedge} is $\psi_*(y)=|y|^3/6$.
\end{example}

\section{Proofs}\label{sec:proofs}

For $\gamma\in\Pi(\mu_0,\mu_1)$, we write the objective in \eqref{eq:problem} as
$$J_K(\gamma):=\int\Phi d\gamma-\frac1{2K}\|m_\gamma-\id\|_{L^2(\mu_0)}^2.$$

\subsection{Proofs for Section~\ref{sec:problem}}\label{subsec:proofs-problem}

For $\pi\in\Pi(\mu_0,\mu_1)$ and $h\in L^2(\mu_0)$, the integral of $h(x)(y-x)$ under $\pi$ equals $K\int hh_\pi d\mu_0$. Completing the square as in \eqref{eq:penalty}, we obtain
\begin{equation}\label{eq:square}
 J_K(\pi)=\int\Bigl(\Phi(x,y)-h(x)(y-x)+\frac K2h(x)^2\Bigr)\pi(dx,dy)-\frac K2\|h-h_\pi\|_{L^2(\mu_0)}^2.
\end{equation}

\begin{proof}[Proof of Proposition~\ref{prop:foc}]
\textup{(i)} Let $E\ge0$ be the difference between the two sides of \eqref{eq:hedge}. The coupling $\gamma$ is carried by $\supp\mu_0\times\supp\mu_1$. Integrating $E$ with respect to $\gamma$ and using \eqref{eq:square} with $\pi=\gamma$, we obtain
\begin{equation}\label{eq:dual-gap}
 \int\varphi d\mu_0+\int\psi d\mu_1-J_K(\gamma)=\int E d\gamma+\frac K2 \|h-h_\gamma\|_{L^2(\mu_0)}^2.
\end{equation}
Both summands are nonnegative, which proves the inequality and its case of equality. Since \eqref{eq:dual-gap} holds for every coupling, $\int\varphi d\mu_0+\int\psi d\mu_1$ is at least $P_K(\Phi)$. In the case of equality it is equal to $J_K(\gamma)\le P_K(\Phi)$, and therefore $\gamma$ is optimal.

\textup{(ii)} By Proposition~\ref{prop:duality}, there are semi-static superhedges $(\varphi_n,\psi_n,h_n)$ with costs $U_n\le P_K(\Phi)+4^{-n}$. Let $E_n\ge0$ be the difference between the two sides of \eqref{eq:hedge} for the $n$th superhedge. For every optimal coupling $\gamma$, \eqref{eq:dual-gap} yields
$$\int E_n d\gamma\le4^{-n}\quad\text{and}\quad \|h_n-h_K\|_{L^2(\mu_0)}\le(2/K)^{1/2} 2^{-n}.$$
Since the second bound is summable in $n$, the sequence $(h_n)$ converges $\mu_0$-a.e. Let $A_0\subseteq\supp\mu_0$ be the Borel set on which it converges, and take the version $h_K:=\lim_nh_n$ on $A_0$ and $h_K:=0$ elsewhere. Define
$$\Gamma:=\bigl\{(x,y)\in A_0\times\supp\mu_1: E_n(x,y)\to0\bigr\}.$$
The functions $E_n$ do not depend on the optimal coupling. For every optimal coupling $\gamma$ we have $\sum_n\int E_n d\gamma<\infty$, hence $E_n\to0$ $\gamma$-a.s.\ and $\gamma(\Gamma)=1$.

Now let $(x,y),(x',z)\in\Gamma$. In the combination $E_n(x,z)+E_n(x',y)-E_n(x,y)-E_n(x',z)$, the static payoffs and the terms in $h_n^2$ cancel, and we obtain
$$\begin{aligned}
 &E_n(x,z)+E_n(x',y)-E_n(x,y)-E_n(x',z)\\
 &=\bigl(h_n(x')-h_n(x)\bigr)(y-z)-\bigl[\Phi(x',y)-\Phi(x',z)-\Phi(x,y)+\Phi(x,z)\bigr].
\end{aligned}$$
Since $E_n\ge0$, the left-hand side is at least $-E_n(x,y)-E_n(x',z)$, which tends to zero. Letting $n\to\infty$ on the right-hand side, we obtain \eqref{eq:exchange}.
\end{proof}

The same sequence of superhedges yields the monotonicity principle announced in Remark~\ref{rem:weak-monotonicity}. For $x\in\R$ and $p\in\Pc_2(\R)$, let
$$C_K^\Phi(x,p):=\frac{1}{2K}\left(\int y p(dy)-x\right)^2-\int\Phi(x,y) p(dy).$$
Then $-P_K(\Phi)$ is the infimum of $\int C_K^\Phi(x,\gamma_x) \mu_0(dx)$ over $\gamma\in\Pi(\mu_0,\mu_1)$. A set $\mathcal G\subseteq\R\times\Pc_2(\R)$ is \emph{$C_K^\Phi$-monotone} in the sense of \cite[Definition~2.1]{BP22} if, for every $n\ge1$, all $(x_i,p_i)\in\mathcal G$ and all $q_i\in\Pc_2(\R)$, $1\le i\le n$,
\begin{equation}\label{eq:kernel-monotonicity}
 \sum_{i=1}^n q_i=\sum_{i=1}^n p_i\quad\Longrightarrow\quad \sum_{i=1}^n C_K^\Phi(x_i,p_i)\le\sum_{i=1}^n C_K^\Phi(x_i,q_i).
\end{equation}
This means that the total cost cannot be lowered by replacing the conditional laws $p_i$ with laws $q_i$ that have the same sum.

\begin{proposition}[Monotonicity principle for weak transport]\label{prop:weak-monotonicity}
A coupling $\gamma\in\Pi(\mu_0,\mu_1)$ is optimal if and only if there is a Borel set $A$ of full $\mu_0$-measure such that $\{(x,\gamma_x):x\in A\}$ is $C_K^\Phi$-monotone. Moreover, there is a single $C_K^\Phi$-monotone Borel set $\mathcal G\subseteq\R\times\Pc_2(\R)$ such that, for every optimal coupling $\gamma$, $(x,\gamma_x)\in\mathcal G$ for $\mu_0$-a.e.\ $x$.
\end{proposition}

\begin{proof}[Proof of Proposition~\ref{prop:weak-monotonicity}]
The first statement is \cite[Theorem~2.2(b)]{BP22} with $r=2$, because $C_K^\Phi$ is convex in $p$, jointly continuous on $\R\times(\Pc_2(\R),\Wc_2)$ and bounded in absolute value by $c_K(1+x^2+\int y^2 p(dy))$ for some $c_K<\infty$. It remains to construct the set $\mathcal G$.

For $x\in\R$ and $p\in\Pc_2(\R)$, let
$$R_n(x,p):=C_K^\Phi(x,p)+\varphi_n(x)+\int\psi_n dp.$$
These functions are continuous, and they are nonnegative, as we see by integrating \eqref{eq:hedge} against $p$ and completing the square in $h_n(x)$. Every optimal coupling $\gamma$ satisfies $\int R_n(x,\gamma_x) \mu_0(dx)=U_n-P_K(\Phi)\le4^{-n}$. The Borel set $\mathcal G:=\{(x,p):R_n(x,p)\to0\}$ thus contains $(x,\gamma_x)$ for $\mu_0$-a.e.\ $x$. If $(x_i,p_i)\in\mathcal G$ and $\sum_iq_i=\sum_ip_i$, the static payoffs cancel and
$$\sum_i\bigl(C_K^\Phi(x_i,q_i)-C_K^\Phi(x_i,p_i)\bigr)=\sum_i\bigl(R_n(x_i,q_i)-R_n(x_i,p_i)\bigr)\ge-\sum_iR_n(x_i,p_i)\to0,$$
which proves \eqref{eq:kernel-monotonicity}.
\end{proof}

\subsection{Proofs for Section~\ref{sec:mean}}\label{subsec:proofs-mean}

Let $\Gamma$ and $h_K$ be as in Proposition~\ref{prop:foc}\textup{(ii)}, and let $\Gamma_x:=\{y:(x,y)\in\Gamma\}$ denote the section of $\Gamma$ at $x$.

\begin{proof}[Proof of Proposition~\ref{thm:mean}]
For $x<x'$ in $\supp\mu_0$ and $z<y$ in $\supp\mu_1$, we integrate the bounds on $\Phi_{xy}$ over $[x,x']\times[z,y]$ and obtain
\begin{equation}\label{eq:mixed}
 \lambda_-(x'-x)(y-z) \le \Phi(x',y)-\Phi(x',z)-\Phi(x,y)+\Phi(x,z) \le \lambda_+(x'-x)(y-z).
\end{equation}
Let $(x,y),(x',z)\in\Gamma$ with $x<x'$. Inserting \eqref{eq:mixed} in \eqref{eq:exchange}, with $y$ and $z$ interchanged if $y<z$, and dividing by $y-z$, we have
\begin{align}
 y>z\quad&\Longrightarrow\quad h_K(x')-h_K(x)\ge\lambda_-(x'-x),\label{eq:mean-lower}\\
 y<z\quad&\Longrightarrow\quad h_K(x')-h_K(x)\le\lambda_+(x'-x).\label{eq:mean-upper}
\end{align}

Let $\gamma$ be an optimal coupling and $m:=\id+Kh_K$. The Borel set $A$ of all $x\in\supp\mu_0$ such that $\gamma_x$ is carried by $\Gamma_x$ and has mean $m(x)$ has full $\mu_0$-measure. Let $x<x'$ be points of $A$. If $m(x')<m(x)$, there are $y\in\Gamma_x$ and $z\in\Gamma_{x'}$ with $z\le m(x')<m(x)\le y$, and \eqref{eq:mean-lower} yields $m(x')-m(x)\ge(1+K\lambda_-)(x'-x)$. In the case $m(x')>m(x)$ we can choose $y<z$, and \eqref{eq:mean-upper} yields $m(x')-m(x)\le(1+K\lambda_+)(x'-x)$. This proves \eqref{eq:mean-slopes} on $A$. In particular, $m$ is Lipschitz on the dense subset $A$ of $\supp\mu_0$, and its continuous extension to $\supp\mu_0$ satisfies \eqref{eq:mean-slopes}.

For $x\in A$, the set $\Gamma_x$ contains a dense subset of the support of $\gamma_x$. If $x<x'$ are points of $A$ such that neither of the supports of $\gamma_x$ and $\gamma_{x'}$ lies entirely below the other, then \eqref{eq:mean-lower} and \eqref{eq:mean-upper} both apply, and
\begin{equation}\label{eq:overlap}
 \lambda_-\le\frac{h_K(x')-h_K(x)}{x'-x}\le\lambda_+.
\end{equation}
\end{proof}

\begin{proof}[Proof of Theorem~\ref{cor:factor}]
\textup{(i)} Let $\gamma$ be an optimal coupling, and let $m$ and $A$ be as in the proof of Proposition~\ref{thm:mean}. Let $\pi$ be the law of $(m(X),Y)$ under $\gamma$, which belongs to $\mathcal M(\zeta_K,\mu_1)$, and let $x<x'$ be points of $A$ with $m(x)=m(x')$. Then $h_K(x')-h_K(x)=-(x'-x)/K$. For small impact, this difference is strictly less than $\lambda_-(x'-x)$, and by \eqref{eq:mean-lower} no point of $\Gamma_x$ is larger than a point of $\Gamma_{x'}$. In the anti-monotone case, it is strictly greater than $\lambda_+(x'-x)$, and \eqref{eq:mean-upper} yields the reverse order. Two laws with equal means whose supports are ordered are concentrated at their mean. Thus
\begin{equation}\label{eq:factor-dirac}
 x\ne x' \text{ in }A \text{ and } m(x)=m(x')\quad\Longrightarrow\quad \gamma_x=\gamma_{x'}=\delta_{m(x)}.
\end{equation}
In particular, $\gamma_x$ depends on $x\in A$ only through $m(x)$. We disintegrate $\mu_0$ with respect to $m$. For $\zeta_K$-a.e.\ $z$, the conditional law of $X$ given $m(X)=z$ is concentrated on $A\cap m^{-1}(\{z\})$, and all the laws $\gamma_x$ on this set coincide by \eqref{eq:factor-dirac}. Their average under this conditional law is $\pi_z$. Hence $\gamma_x=\pi_{m(x)}$ for $\mu_0$-a.e.\ $x$, which is \eqref{eq:factor}.

\textup{(ii)} For $\zeta\cv\mu_1$ and $\pi\in\mathcal M(\zeta,\mu_1)$, let $(X,Z,Y)$ have law $\eta^\zeta(dx,dz)\pi_z(dy)$. Then $\E[Y\mid X,Z]=Z$, even if $\eta^\zeta$ splits an atom of $\mu_0$. By the estimate following (6.10) in the proof of \cite[Theorem~3.2(ii)]{PIMOTI},
$$\E[\Phi(X,Y)]-\frac1{2K}\E[(Z-X)^2]
 \le P_K(\Phi)-\frac1{2K}\E[(Z-m_K(X))^2]
 \le P_K(\Phi)-\frac{\Wc_2(\zeta,\zeta_K)^2}{2K},$$
where the last inequality holds because $(Z,m_K(X))$ is a coupling of $\zeta$ and $\zeta_K$. Since this bound does not depend on $\pi$, the expression in braces in \eqref{eq:factor-price} is less than $P_K(\Phi)$ for every $\zeta\ne\zeta_K$.

By Proposition~\ref{thm:mean}, $m_K$ is nondecreasing for small impact and nonincreasing in the anti-monotone case, which implies
$$\eta^{\zeta_K}=(\id,m_K)_\#\mu_0,\qquad
 \int(z-x)^2 \eta^{\zeta_K}(dx,dz)=\|m_K-\id\|_{L^2(\mu_0)}^2.$$
For $\pi\in\mathcal M(\zeta_K,\mu_1)$, the coupling $\gamma'(dx,dy):=\mu_0(dx)\pi_{m_K(x)}(dy)$ satisfies $m_{\gamma'}=m_K$. Hence
$$\int\Phi(x,y) \eta^{\zeta_K}(dx,dz) \pi_z(dy)
 -\frac1{2K}\int(z-x)^2 \eta^{\zeta_K}(dx,dz)=J_K(\gamma').$$
By part~\textup{(i)}, every optimal coupling is of this form. The maximum in \eqref{eq:factor-price} is therefore attained at $\zeta_K$ and equals $P_K(\Phi)$, and $\pi$ attains the inner supremum there if and only if $\gamma'$ is optimal.
\end{proof}

\begin{proof}[Proof of Proposition~\ref{prop:affine}]
For $\Phi$ of the form \eqref{eq:affine-payoff}, the identity \eqref{eq:square} with $h=\theta$ reads
\begin{equation}\label{eq:affine-square}
 J_K(\gamma)=\int\Bigl(f+\theta \id+\frac K2 \theta^2\Bigr)d\mu_0+\int g d\mu_1-\frac1{2K}\|m_\gamma-s_K\|_{L^2(\mu_0)}^2.
\end{equation}
By Jensen's inequality, the law of $m_\gamma(X)$ is dominated by $\mu_1$ in convex order. Since $s_K(X)$ has law $\alpha_K$, it follows from \eqref{eq:defect} that
$$\|m_\gamma-s_K\|_{L^2(\mu_0)}\ge\delta(\alpha_K,\mu_1)=\|T_K\circ s_K-s_K\|_{L^2(\mu_0)}.$$
This bound is attained. Indeed, $(T_K)_\#\alpha_K\cv\mu_1$, and for a martingale coupling $\pi$ of these two laws, which exists by Strassen's theorem in \cite{Strassen1965}, the coupling $\gamma=\mu_0(dx)\pi_{T_K(s_K(x))}(dy)$ satisfies $m_\gamma=T_K\circ s_K$. Together with \eqref{eq:affine-square} and Theorem~\ref{thm:structure}\textup{(i)}, this proves \eqref{eq:affine-price} and $m_K=T_K\circ s_K$, and the optimal couplings are those with $m_\gamma=m_K$. By Theorem~\ref{thm:structure}\textup{(ii)}, $T_K=\id$ $\alpha_K$-a.e.\ if and only if $\alpha_K\cv\mu_1$, which is the criterion for $m_K=s_K$.
\end{proof}

\begin{proof}[Proof of Proposition~\ref{thm:bass}]
\textup{(i)} Let $S$ be of the form \eqref{eq:bass-admissible} and let $(S_0,S_1)$ have law $\gamma$. The stochastic integral is a square-integrable martingale, hence
$$b_\gamma(S_0)=\E[S_1-S_0\mid S_0]=\E\Bigl[\int_0^1\beta_t dt \Big| S_0\Bigr].$$
That is, $b_\gamma(S_0)$ is the orthogonal projection of $\beta$ in $L^2(dt\otimes\mathbb P)$ onto the functions of $S_0$, and \eqref{eq:bass-orthogonal} is the Pythagorean identity.

To attain the lower bound, we choose the disintegration of $\gamma$ such that $\int y^2 \gamma_x(dy)<\infty$ for every $x$. The function $f(x,w)=G_{\gamma_x}(F(w))$, where $F$ is the standard normal distribution function, is jointly Borel. Let $S_0$ have law $\mu_0$ and be independent of $W$. Then $(S_0,f(S_0,W_1))$ has law $\gamma$, and by the martingale representation theorem in the filtration generated by $S_0$ and $W$,
$$M_t=m_\gamma(S_0)+\int_0^t\sigma_s dW_s\quad\text{with}\quad \E\int_0^1\sigma_s^2 ds<\infty\quad\text{and}\quad M_1=f(S_0,W_1).$$
The process in \eqref{eq:bass-implementation} therefore satisfies $S_1=M_1$ and $dS_t=b_\gamma(S_0)dt+\sigma_t dW_t$, and the last term in \eqref{eq:bass-orthogonal} vanishes. Given $S_0=x$, the process $M$ is the martingale $\E[f(x,W_1)\mid(W_s)_{s\le t}]$, that is, the Bass martingale from $\delta_{m_\gamma(x)}$ to $\gamma_x$.

\textup{(ii)} If $\gamma$ is the law of $(S_0,S_1)$, then by \eqref{eq:bass-orthogonal} the objective in \eqref{eq:bass-price} equals
$$J_K(\gamma)-\frac1{2K} \E\int_0^1\bigl|\beta_t-b_\gamma(S_0)\bigr|^2 dt\le P_K(\Phi).$$
Equality holds if and only if $\gamma$ is optimal and $\beta_t=b_\gamma(S_0)$ for almost every $t$, where $b_\gamma=Kh_K$ by Theorem~\ref{thm:structure}\textup{(i)}. For an optimal coupling $\gamma$, the process constructed in \textup{(i)} has these properties.

\textup{(iii)} Since $\beta_t=m_K(S_0)-S_0$ by \textup{(ii)}, the formula for $\E[S_t\mid S_0]$ follows from \eqref{eq:bass-admissible}. Let $m_K$ be nondecreasing and let $\eta_t$ be the law of $(1-t)S_0+t m_K(S_0)$. For $s,t\in[0,1]$, these nondecreasing functions of $S_0$ at the times $s$ and $t$ form the monotone coupling of $\eta_s$ and $\eta_t$, and
$$\Wc_2(\eta_s,\eta_t) = |t-s| \|m_K-\id\|_{L^2(\mu_0)} = |t-s| \Wc_2(\mu_0,\zeta_K).$$
\end{proof}

\subsection{Proofs for Section~\ref{sec:sm}}\label{subsec:proofs-sm}

\begin{lemma}\label{lem:cuts}
Under the assumptions of Theorem~\ref{cor:factor}, let $\zeta\cv\mu_1$ and $\pi\in\mathcal M(\zeta,\mu_1)$, and let $\gamma^\pi$ denote the composition of $\eta^\zeta$ with $\pi$. Then, for every $t\in\R$,
$$\Gamma^\zeta\bigl((-\infty,t]\times\cdot\bigr)\cv\gamma^\pi\bigl((-\infty,t]\times\cdot\bigr).$$
\end{lemma}

\begin{proof}
Let $1+K\lambda_->0$. Fix $t\in\R$ and put $p:=F_{\mu_0}(t)$. Since $G_{\mu_0}(s)\le t$ if and only if $s\le p$,
$$\gamma^\pi\bigl((-\infty,t]\times\cdot\bigr)=\int_0^p\pi_{G_\zeta(s)} ds.$$
For every $\pi$, this measure is zero if $p=0$ and equals $\mu_1$ if $p=1$. Let $0<p<1$ and $z_0:=G_\zeta(p)$. Then $G_\zeta(s)<z_0$ for $s<F_\zeta(z_0-)$ and $G_\zeta(s)=z_0$ for $F_\zeta(z_0-)<s\le p$, and the image of the Lebesgue measure on $(0,F_\zeta(z_0-))$ under $G_\zeta$ is the restriction of $\zeta$ to $(-\infty,z_0)$. Hence
$$\gamma^\pi\bigl((-\infty,t]\times\cdot\bigr)=(1-w) \pi\bigl((-\infty,z_0)\times\cdot\bigr)+w \pi\bigl((-\infty,z_0]\times\cdot\bigr),$$
where $w:=(p-F_\zeta(z_0-))/\zeta(\{z_0\})$ if $\zeta(\{z_0\})>0$ and $w:=0$ otherwise. The weight $w\in[0,1]$ does not depend on $\pi$. By \cite[Theorem~1.8]{BJ16},
$$\pi^{\lc}(\zeta,\mu_1)\bigl((-\infty,z]\times\cdot\bigr)\cv\pi\bigl((-\infty,z]\times\cdot\bigr)\quad\text{for every }z\in\R,$$
and by monotone convergence as $z\uparrow z_0$ this relation also holds for the half-line $(-\infty,z_0)$. Applying the formula for $\gamma^\pi((-\infty,t]\times\cdot)$ to $\pi$ and to $\pi^{\lc}(\zeta,\mu_1)$, for which $\gamma^\pi=\Gamma^\zeta$, proves the claim.

If $1+K\lambda_+<0$, then $\gamma^\pi((-\infty,t]\times\cdot)=\int_{1-p}^1\pi_{G_\zeta(s)} ds$. With $z_0:=G_\zeta(1-p)$, this measure is a convex combination of $\pi((z_0,\infty)\times\cdot)$ and $\pi([z_0,\infty)\times\cdot)$ whose weights do not depend on $\pi$. By reflection, $\pi^{\rc}(\zeta,\mu_1)$ minimizes $\pi([z,\infty)\times\cdot)$ in convex order among all $\pi\in\mathcal M(\zeta,\mu_1)$, for every $z\in\R$, and the claim follows as before.
\end{proof}

\begin{proof}[Proof of Theorem~\ref{thm:curtain}]
\textup{(i)} Let $I:=\conv(\supp\mu_0)$, $J:=\conv(\supp\mu_1)$ and $L:=\max\{|\lambda_-|,|\lambda_+|\}$, which bounds $|\Phi_{xy}|$ on $I\times J$. Fix $x_0\in I$ and $y_0\in J$, and set $H(t,y):=\Phi_x(t,y)-\Phi_x(t,y_0)$. For each $t\in I$, the function $H(t,\cdot)$ is strictly convex and $L$-Lipschitz on $J$ and vanishes at $y_0$. For $(x,y)\in I\times J$,
$$\Phi(x,y)-\Phi(x_0,y)-\Phi(x,y_0)+\Phi(x_0,y_0)=\int_I\bigl(\mathbf 1_{\{t<x\}}-\mathbf 1_{\{t<x_0\}}\bigr)H(t,y)dt,$$
and the absolute value of the integrand integrates to at most $L|x-x_0||y-y_0|$. This bound is integrable under every coupling of $\mu_0$ and $\mu_1$, because both laws have finite second moments.

Let $\zeta\cv\mu_1$ and $\pi\in\mathcal M(\zeta,\mu_1)$, and let $\gamma^\pi$ be the composition of $\eta^\zeta$ with $\pi$. Since $\gamma^\pi$ and $\Gamma^\zeta$ are couplings of $\mu_0$ and $\mu_1$, the last three terms on the left-hand side have equal integrals under both, as does $\mathbf 1_{\{t<x_0\}}H(t,y)$ for each $t\in I$. By Fubini's theorem and $\mathbf 1_{\{t<x\}}=1-\mathbf 1_{\{x\le t\}}$,
\begin{equation}\label{eq:cut-identity}
 \int\Phi d\Gamma^\zeta-\int\Phi d\gamma^\pi
 =\int_I\left(\int H(t,y) \gamma^\pi\bigl((-\infty,t]\times dy\bigr)-\int H(t,y) \Gamma^\zeta\bigl((-\infty,t]\times dy\bigr)\right)dt.
\end{equation}
Both measures in the integrand are carried by $J$, and $H(t,\cdot)$ extends to a convex function on $\R$. By Lemma~\ref{lem:cuts}, the integrand is nonnegative for every $t\in I$. Hence $\int\Phi d\gamma^\pi\le\int\Phi d\Gamma^\zeta$ for every $\pi\in\mathcal M(\zeta,\mu_1)$, and $\mathcal V_\Phi(\zeta)=\int\Phi d\Gamma^\zeta$ because $\Gamma^\zeta$ is itself such a composition.

Suppose now that $\pi$ attains the inner supremum. Then the integrand in \eqref{eq:cut-identity} vanishes for a.e.\ $t\in I$. For such $t$, the measures $\nu:=\Gamma^\zeta((-\infty,t]\times\cdot)$ and $\nu':=\gamma^\pi((-\infty,t]\times\cdot)$ have mass $F_{\mu_0}(t)$ and satisfy $\nu\cv\nu'$ and $\int H(t,\cdot)d\nu=\int H(t,\cdot)d\nu'$. If this mass is positive, Strassen's theorem in \cite{Strassen1965} provides a martingale coupling of the two normalized measures. For this coupling, Jensen's inequality for the strictly convex function $H(t,\cdot)$ is an equality, and the coupling is concentrated on the diagonal. Hence $\nu=\nu'$, which is trivial if the mass is zero. For every Borel set $B$, both sides of
$$\gamma^\pi\bigl((-\infty,t]\times B\bigr)=\Gamma^\zeta\bigl((-\infty,t]\times B\bigr)$$
are right-continuous in $t$, and the identity extends from a.e.\ $t\in I$ to every $t\in I$ with $t<\sup I$. For $t<\inf I$ both sides vanish, and for $t\ge\sup I$ both are $\mu_1(B)$. Thus $\gamma^\pi=\Gamma^\zeta$, and the converse implication is clear.

\textup{(ii)} By part~\textup{(i)}, the inner supremum in \eqref{eq:factor-price} equals $\int\Phi d\Gamma^\zeta$ for every $\zeta\cv\mu_1$. Theorem~\ref{cor:factor}\textup{(ii)} then yields \eqref{eq:curtain-price} and shows that $\zeta_K$ is the unique maximizing law.

\textup{(iii)} Let $\gamma$ be an optimal coupling. By Theorem~\ref{cor:factor}, $\gamma(dx,dy)=\mu_0(dx)\pi_{m_K(x)}(dy)$ for some $\pi\in\mathcal M(\zeta_K,\mu_1)$ that attains the inner supremum in \eqref{eq:factor-price} at $\zeta_K$. As shown in the proof of Theorem~\ref{cor:factor}, $\eta^{\zeta_K}=(\id,m_K)_\#\mu_0$, and $\gamma$ is therefore the composition of $\eta^{\zeta_K}$ with $\pi$. By part~\textup{(i)}, $\gamma=\Gamma^{\zeta_K}$. This coupling is $\mu_0(dx)\pi_{m_K(x)}(dy)$ with $\pi=\pi^{\lc}(\zeta_K,\mu_1)$ if $1+K\lambda_->0$ and with $\pi=\pi^{\rc}(\zeta_K,\mu_1)$ if $1+K\lambda_+<0$.
\end{proof}

\begin{lemma}\label{lem:gamma-lm}
If $\Phi$ satisfies the martingale Spence--Mirrlees condition, then the set $\Gamma$ of Proposition~\ref{prop:foc}\textup{(ii)} is left-monotone.
\end{lemma}

\begin{proof}
Let $x<x'$ and $y_-<y_+$ be such that $(x,y_-)$, $(x,y_+)$ and $(x',y_0)$ belong to $\Gamma$, and let
$$D(y):=\Phi(x',y)-\Phi(x,y)=\int_x^{x'}\Phi_x(s,y)ds.$$
By \eqref{eq:exchange}, the strictly convex function $y\mapsto D(y)-(h_K(x')-h_K(x))y$ is at $y_0$ at least as large as at $y_-$ and at $y_+$. As in the proof of \cite[Theorem~3.3]{BHT17}, this excludes $y_0\in(y_-,y_+)$.
\end{proof}

\begin{proof}[Proof of Proposition~\ref{thm:shadow}]
Let $\gamma$ be optimal and let $\Gamma$ be as in Lemma~\ref{lem:gamma-lm}. Fix a Borel version of $m_K$ and put $G=G_{\mu_0}$. To construct a lifted martingale transport plan $\hat\pi$ as in \cite{BJ21}, start with
$$
 ds\,\delta_{m_K(G(s))}(dz)\,\gamma_{G(s)}(dy).
$$
For each atom $x$ of $\mu_0$, put $p_x=\mu_0(\{x\})$ and $I_x=(F_{\mu_0}(x-),F_{\mu_0}(x))$. Since $\delta_{m_K(x)}\cv\gamma_x$ by Theorem~\ref{thm:structure}\textup{(i)}, \cite[Theorem~1.1]{BJ21} provides a lifted shadow coupling from $dr\,\delta_{m_K(x)}(dz)$ to $\gamma_x$. On $I_x$ replace the above measure by $p_x$ times this coupling, with $s=F_{\mu_0}(x-)+p_x r$. Thus $\hat\pi$ has source $ds\,\delta_{m_K(G(s))}(dz)$ and $(G(s),y)$ has law $\gamma$, since the $y$-marginal on $I_x$ is still $p_x\gamma_x$.

Restrict to $z=m_K(G(s))$ and $(G(s),y)\in\Gamma$. Discard the countably many endpoints of the $I_x$ and on each $I_x$ intersect with the rescaled monotone set of full measure of the corresponding lifted shadow coupling. The resulting Borel set has full $\hat\pi$-measure and is monotone. Indeed, for $s<s'$ with $G(s)<G(s')$ this follows from the left-monotonicity of $\Gamma$, and for $G(s)=G(s')$ from the construction on $I_{G(s)}$.

By the equivalence of \textup{(3)} and \textup{(4)} in \cite[Theorem~1.1]{BJ21}, the $y$-marginal up to $s=F_{\mu_0}(t)$ is the shadow in $\mu_1$ of the corresponding $z$-marginal. Since $G(s)\le t$ if and only if $s\le F_{\mu_0}(t)$, this is \eqref{eq:shadow} for $\gamma$. Since $m_K$ is common to all optimal couplings by Theorem~\ref{thm:structure}\textup{(i)}, these identities determine $\gamma$ uniquely.
\end{proof}

\begin{proof}[Proof of Proposition~\ref{prop:lifted}]
If $m_K$ is nondecreasing on $\supp\mu_0$, then $m_K\circ G_{\mu_0}=G_{\zeta_K}$ a.e., since both functions are nondecreasing and have law $\zeta_K$ under Lebesgue measure. Thus the lift in the preceding proof is the quantile lift. Under $\hat\pi$, the pair $(z,y)$ has the law of $(m_K(X),Y)$ under $\gamma^*$. By \cite[Section~3.1.1]{BJ21}, this law is the left-curtain coupling.
\end{proof}

\begin{proof}[Proof of Proposition~\ref{thm:two-graph}]
By Lemma~\ref{lem:gamma-lm} and the proof of \cite[Corollary~1.6]{BJ16}, the section $\Gamma_x$ has at most two points for all $x$ outside a countable set $N$. Since $\mu_0$ has no atoms, $\mu_0(N)=0$.

Let $\gamma^*$ be the optimal coupling, fix a Borel version of $m_K$, and let $\mathcal X$ be the Borel set of full $\mu_0$-measure of all $x\notin N$ such that $\gamma^*_x$ is carried by $\Gamma_x$ and has mean $m_K(x)$. We denote by $d(x)\le u(x)$ the points charged by $\gamma^*_x$ if $x\in\mathcal X$, and put $d=u=m_K$ outside $\mathcal X$. These functions are Borel by \cite[Lemma~5.5]{BJ16}. The weights in \eqref{eq:two-graph} are determined by the mean as in \cite[Proposition~3.4]{BHT17}, which yields \eqref{eq:weights}, and we set $q=0$ where $d=u$.

For $x\in\mathcal X$, the points $d(x)$ and $u(x)$ are charged by $\gamma^*_x$ and therefore belong to $\Gamma_x$. The left-monotonicity of $\Gamma$ then implies \eqref{eq:lm-graphs}. Suppose now that $m_K$ is nondecreasing on $\mathcal X$, and let $x<x'$ be points of $\mathcal X$. Since $\gamma^*_{x'}$ has mean $m_K(x')$, we have $u(x')\ge m_K(x')\ge m_K(x)$. If $d(x)=u(x)$, then $u(x)=m_K(x)$ and hence $u(x')\ge u(x)$. If $d(x)<u(x)$, then by \eqref{eq:weights}, $u(x')>d(x)$. Since \eqref{eq:lm-graphs} excludes $u(x')\in(d(x),u(x))$, it follows that $u(x')\ge u(x)$.
\end{proof}

\begin{proof}[Proof of Corollary~\ref{cor:potential}]
\textup{(i)} Fix $t\in\R$ and write $\mu_1^t:=\gamma^*((-\infty,t]\times\cdot)$. By Proposition~\ref{thm:shadow}, $\mu_1^t$ is the shadow of $\zeta^t$ in $\mu_1$, and \eqref{eq:potential} follows from \cite[Theorem~2]{BHN22}.

\textup{(ii)} Let $\mathcal X$ be the set constructed in the proof of Proposition~\ref{thm:two-graph}, and let $t\in\mathcal X$. By \textup{(i)}, $E_t^{\rm c}=P_{\mu_1}-P_{\mu_1^t}$ is the modified potential of $\gamma^*((t,\infty)\times\cdot)$. By \eqref{eq:lm-graphs}, neither $d(x)$ nor $u(x)$ lies in $(d(t),u(t))$ for $x>t$ in $\mathcal X$. Since $\mu_0(\mathcal X)=1$, it follows from \eqref{eq:two-graph} that this measure does not charge $(d(t),u(t))$, and hence $E_t^{\rm c}$ is affine on $[d(t),u(t)]$.

For $k=d(t)$ or $k=u(t)$, we have $k\notin(d(x),u(x))$ for $x<t$ in $\mathcal X$ by \eqref{eq:lm-graphs}, and also for $x=t$. The function $y\mapsto(k-y)^+$ is thus affine on $[d(x),u(x)]$ for $\mu_0$-a.e.\ $x\le t$, and $P_{\mu_1^t}(k)=P_{\zeta^t}(k)$ by \eqref{eq:two-graph}, that is, $E_t(k)=E_t^{\rm c}(k)$.
\end{proof}

\subsection{Proofs for Section~\ref{sec:ht}}\label{subsec:proofs-ht}

\begin{proof}[Proof of Lemma~\ref{lem:disp-maps}]
The function $\delta F:=F_1-F_\zeta$ vanishes at $\ell$ and at $r$, and by \textup{(D2)} it changes sign only once, from positive to negative. Its integral $P_{\mu_1}-P_\zeta$ also vanishes at both endpoints, because the two laws have equal means. It is therefore nonnegative, which means that $\zeta\cv\mu_1$.

Assumption~3.3 of \cite{HT16} thus holds for the pair $(\zeta,\mu_1)$. Since $z^*$ is the only local maximizer of $\delta F$, Assumption~3.6 holds as well, and the construction of \cite[Section~3.3]{HT16} ends after Step~1. Part~\textup{(ii)} is \cite[Theorem~3.10(i)]{HT16}. By \cite[Eq.~(3.11) and Remarks~3.8 and~3.9]{HT16}, the two maps are right-continuous, $T_d(z^*)=T_u(z^*)=z^*$, and $\ell<T_d(z)\le z^*<z<T_u(z)$ for $z\in(z^*,r_\zeta)$. Since $\zeta$ and $\mu_1$ have no atoms, \eqref{eq:lc-mass} and \eqref{eq:lc-mean} are Eqs.~(7) and~(8) of \cite{HN22}, and integrating the differential equations of \cite[Theorem~3.10(ii)]{HT16} from $z^*$ yields \eqref{eq:lc-ode}.

By \textup{(D1)}, the law $\zeta$ has no atoms and charges every subinterval of $[z^*,r_\zeta]$, and $0<p<1$ on $(z^*,r_\zeta)$. The integrals in \eqref{eq:lc-ode} are therefore continuous and strictly increasing in $z$. Since $F_1$ is continuous and strictly increasing on $[z^*,r]$ and $\delta F$ is continuous and strictly increasing on $[\ell,z^*]$, the map $T_u$ is continuous and strictly increasing and the map $T_d$ is continuous and strictly decreasing on $[z^*,r_\zeta)$. By \eqref{eq:lc-mass}, $F_1(T_u(z))-\delta F(T_d(z))=F_\zeta(z)$ tends to $1$ as $z\uparrow r_\zeta$. Since $F_1<1$ on $[z^*,r)$ and $\delta F>0$ on $(\ell,z^*]$, it follows that $T_u(z)\to r$ and $T_d(z)\to\ell$.
\end{proof}

Theorem~\ref{thm:dispersion}\textup{(ii)} and Proposition~\ref{prop:disp-hedge} rest on the following lemma, the counterpart of \cite[Lemma~5.1]{HT16} for the adjusted payoff $\Phi(x,y)-h(x) y$. Its proof requires no second derivatives in the terminal price.

\begin{lemma}\label{lem:disp-verification}
Assume \textup{(a)} and \textup{(b)}. Let $m$ be Lipschitz and strictly increasing on $I$ with $m_\#\mu_0$ satisfying the dispersion assumption with respect to $\mu_1$, and define $x^*$, $d$, $u$ and $x_1$ as in Section~\ref{subsec:disp-main}. Let $h$ be any continuous function on $I$, continuously differentiable on $(x^*,b]$, satisfying \eqref{eq:disp-hedge} and \eqref{eq:disp-link}. The identity $m=\id+Kh$ is not required. For this $h$, let $\xi$ and $\psi_*$ be as in Proposition~\ref{prop:disp-hedge}. Then there is a continuous function $A$ on $I$ such that
\begin{equation}\label{eq:disp-potentials}
 A(x)+\psi_*(y) \ge \Phi(x,y)-h(x) y, \quad (x,y)\in I\times J,
\end{equation}
with equality if and only if $y=m(x)$ when $x\le x^*$, and $y\in\{d(x),u(x)\}$ when $x>x^*$.
\end{lemma}

\begin{proof}
Let $c(x,y):=\Phi(x,y)-h(x) y$ on $I\times J$. The functions $c$, $c_y=\Phi_y-h$ and $\xi$ are continuous, and $\psi_*'(y)=c_y(\xi(y),y)$. On $(x^*,b]\times J$, the derivative $c_x(x,y)=\Phi_x(x,y)-h'(x) y$ is continuous, and it is bounded because $|h'|\le\max_{I\times J}|\Phi_{xy}|$ on $(x^*,b]$ by \eqref{eq:disp-hedge}.

We first define $A$ on $[x^*,b]$ as the continuous function with $A(x^*)=c(x^*,z^*)$ and
$$A'(x)=c_x(x,d(x))=c_x(x,u(x)), \quad x\in(x^*,b],$$
where the second equality restates \eqref{eq:disp-hedge}. By \textup{(b)}, the function $y\mapsto c_x(x,y)-A'(x)$ is strictly convex. Since it vanishes at $d(x)$ and at $u(x)$, it is negative for $d(x)<y<u(x)$, that is, for $\xi(y)<x$, and positive for $\xi(y)>x$. For fixed $y\in J$, the function $x\mapsto c(x,y)-A(x)$ therefore increases strictly on $[x^*,\xi(y)]$ and decreases strictly on $[\xi(y),b]$, and its maximum
$$V(y):=\max_{x\in[x^*,b]}\bigl\{c(x,y)-A(x)\bigr\}$$
is attained only at $\xi(y)$. Since $c_y$ is continuous, the envelope theorem yields $V'(y)=c_y(\xi(y),y)=\psi_*'(y)$ on $J$. Both functions vanish at $z^*$, because $V(z^*)=c(x^*,z^*)-A(x^*)=0$, and hence $V=\psi_*$. By the definition of $V$, this is \eqref{eq:disp-potentials} for $x\in[x^*,b]$, with equality if and only if $x=\xi(y)$, that is, $y\in\{d(x),u(x)\}$. For $x=x^*$ these two points coincide with $m(x^*)$.

It remains to consider $x\in[a,x^*)$. Let $x'\in(x^*,b]$ be the point with $d(x')=m(x)$. Then $x_1(x')=x$. The function $y\mapsto c(x',y)-c(x,y)$ is the sum of $\int_x^{x'}\Phi_x(s,y)ds$ and a linear function, and it is therefore strictly convex on $J$ by \textup{(b)}. Equation \eqref{eq:disp-link} at $x'$ states that $c_y(x',m(x))=c_y(x,m(x))$. Moreover, \eqref{eq:disp-potentials} for $x'$ is an equality at $y=d(x')=m(x)$. Hence, for $y\in J$,
$$c(x,y)-c(x,m(x)) \le c(x',y)-c(x',m(x)) \le \psi_*(y)-\psi_*(m(x)),$$
where the first inequality is strict unless $y=m(x)$. This is \eqref{eq:disp-potentials} for $x$ and its case of equality, with $A(x):=c(x,m(x))-\psi_*(m(x))$. Finally, $A$ is continuous on $I$ because $m(x^*)=z^*$ and $\psi_*(z^*)=0$.
\end{proof}

\begin{proof}[Proof of Theorem~\ref{thm:dispersion}]
Let $m$ be a Lipschitz and strictly increasing function on $I$ such that $\zeta=m_\#\mu_0$ satisfies the dispersion assumption with respect to $\mu_1$. Then $F_\zeta\circ m=F_0$, and therefore $F_\zeta(d(x))=F_0(x_1(x))$ for every $x\in(x^*,b]$. With $z=m(x)$, differentiation of the two identities in \eqref{eq:lc-ode} yields \eqref{eq:disp-up} and \eqref{eq:disp-down}, where we used that $q=p\circ m$ and that $qf_0$ is continuous on $(x^*,b]$. This is the first assertion of part~\textup{(ii)}.

\textup{(i)} Since $1+K\lambda_->0$, the function $m_K$ is nondecreasing on $I$ by Proposition~\ref{thm:mean}. It is constant on no subinterval, because $\mu_0$ charges every subinterval of $I$ and $\zeta_K$ has no atoms by \textup{(D1)}. Hence $m_K$ is strictly increasing, and \eqref{eq:disp-up} and \eqref{eq:disp-down} hold for $m=m_K$. Moreover, the law $\gamma_x$ is the conditional law of $\pi^{\lc}(\zeta_K,\mu_1)$ at $z=m_K(x)$, and therefore $\gamma^*=\mu_0(dx)\gamma_x(dy)$ by Theorem~\ref{thm:curtain}\textup{(iii)}. The support of $\gamma^*$ consists of the graph of $m_K$ on $[a,x^*]$ and the graphs of $d$ and $u$ on $[x^*,b]$, as $f_0>0$ on $I$ and $0<q<1$ on $(x^*,b)$.

We next show that
\begin{equation}\label{eq:disp-exchange}
 \bigl(h_K(x')-h_K(x)\bigr)(y-z) \ge \int_x^{x'}\bigl(\Phi_x(s,y) -\Phi_x(s,z)\bigr)ds = \int_z^y\bigl(\Phi_y(x',t)-\Phi_y(x,t)\bigr)dt
\end{equation}
for all points $(x,y)$ and $(x',z)$ in the support of $\gamma^*$. Both integrals equal the right-hand side of \eqref{eq:exchange}. Let $\Gamma$ and the Borel version of $h_K$ be as in Proposition~\ref{prop:foc}\textup{(ii)}. This version agrees $\mu_0$-a.e.\ with the Lipschitz function $h_K$, and $\gamma^*(\Gamma)=1$. Hence \eqref{eq:disp-exchange} holds for all pairs of points of a set of full $\gamma^*$-measure. It extends to the support, because $h_K$ and $\Phi$ are continuous.

To prove \eqref{eq:disp-hedge}, let $x^*<x<x'\le b$. Then $d(x')<u(x)$ and $d(x)<u(x')$. We apply \eqref{eq:disp-exchange} to the points $(x,u(x))$ and $(x',d(x'))$, and then to $(x,d(x))$ and $(x',u(x'))$, and obtain
$$\begin{aligned}
 &\frac1{u(x)-d(x')}\int_x^{x'}\bigl(\Phi_x(s,u(x))-\Phi_x(s,d(x'))\bigr)ds \le h_K(x')-h_K(x)\\
 &\le \frac1{u(x')-d(x)}\int_x^{x'}\bigl(\Phi_x(s,u(x'))-\Phi_x(s,d(x))\bigr)ds.
\end{aligned}$$
As $\Phi_x$, $d$ and $u$ are continuous, both bounds divided by $x'-x$ converge to the right-hand side of \eqref{eq:disp-hedge} when $x'\downarrow x$, and similarly when $x\uparrow x'$. This proves \eqref{eq:disp-hedge}, and $h_K'$ is continuous on $(x^*,b]$.

We turn to \eqref{eq:disp-link}. Let $x'\in(x^*,b]$ with $d(x')>m_K(a)$. For $x\in[a,x^*]$, the inequality \eqref{eq:disp-exchange} at the points $(x,m_K(x))$ and $(x',d(x'))$ reads
$$\bigl(h_K(x')-h_K(x)\bigr)\bigl(m_K(x)-d(x')\bigr) \ge \int_{d(x')}^{m_K(x)}\bigl(\Phi_y(x',t)-\Phi_y(x,t)\bigr)dt.$$
The factor $m_K(x)-d(x')$ is positive for $x>x_1(x')$ and negative for $x<x_1(x')$. We divide by it and let $x$ tend to $x_1(x')$ from either side. The two limits are opposite inequalities, and together they yield \eqref{eq:disp-link} at $x'$. If $d(x')=m_K(a)$, the equation follows by continuity.

\textup{(ii)} It remains to prove the second assertion. Let $\gamma:=\mu_0(dx)\gamma_x(dy)$. By Lemma~\ref{lem:disp-verification}, the triple $(A+h\id+\frac K2h^2,\psi_*,h)$ satisfies \eqref{eq:hedge} on $I\times J$, with equality $\gamma$-a.e. Since $\gamma_x$ has barycenter $m(x)$, we have $h_\gamma=h$, and $\gamma$ is optimal by Proposition~\ref{prop:foc}\textup{(i)}. Under \textup{(a)} and \textup{(b)} there is only one optimal coupling, and therefore $\gamma=\gamma^*$ and $m=m_K$.
\end{proof}

\begin{proof}[Proof of Proposition~\ref{prop:disp-hedge}]
By Theorem~\ref{thm:dispersion}\textup{(ii)}, $m=m_K$ and $\gamma^*=\mu_0(dx)\gamma_x(dy)$. Integrating the definition of $\varphi_*$ with respect to $\mu_0$, we obtain
$$\int\varphi_* d\mu_0+\int\psi_* d\mu_1=\int\Phi d\gamma^*-\frac K2\int h^2 d\mu_0=P_K(\Phi),$$
which is \eqref{eq:disp-duality}.

Let $A$ be the function of Lemma~\ref{lem:disp-verification}. At the points charged by $\gamma_x$ we have $\Phi(x,y)-\psi_*(y)=A(x)+h(x)y$. Since $\gamma_x$ has mean $x+Kh(x)$, it follows that
$$\varphi_*(x)=A(x)+x h(x)+\frac K2 h(x)^2, \quad x\in I.$$
Inserting this in \eqref{eq:disp-superhedge}, we recover \eqref{eq:disp-potentials}, and the cases of equality are those of the lemma.
\end{proof}

\begin{proof}[Proof of Lemma~\ref{lem:disp-x1}]
The derivative of $s\mapsto s+K\Phi_y(s,d(x))$ is at least $1+K\lambda_->0$. Equation \eqref{eq:disp-x1} therefore has at most one solution, and $x_1(x)$ is a solution if $d(x)\ge m(a)$.

Let $d(x)<m(a)$. The function $g(y):=\Phi(x,y)-\Phi(a,y)-(h(x)-h(a))y$ is convex by \textup{(b)}, and the cases of equality $(x,d(x))$ and $(a,m(a))$ in \eqref{eq:disp-superhedge} yield $g(d(x))\ge g(m(a))$. Hence $g'(d(x))\le0$. Since $d(x)<a+Kh(a)$, it follows that
$$d(x)+K\bigl(\Phi_y(x,d(x))-h(x)\bigr)\le d(x)+K\bigl(\Phi_y(a,d(x))-h(a)\bigr)<a+K\Phi_y(a,d(x)),$$
and by monotonicity no $s\in I$ solves \eqref{eq:disp-x1}.
\end{proof}

\begin{proof}[Proof of Proposition~\ref{prop:disp-criterion}]
Let $c:=(\min_I f_0)/(1+K\lambda_+)$, and let $d$ and $u$ be as in Proposition~\ref{thm:two-graph}. Fix a compact set $B\subseteq\{x\in I:d(x)=u(x)\}$. Then $\gamma_x^*=\delta_{m_K(x)}$ for $\mu_0$-a.e.\ $x\in B$, and $|m_K(B)|\le(1+K\lambda_+)|B|$ by Proposition~\ref{thm:mean}, where $|\cdot|$ denotes the Lebesgue measure. Therefore
$$(\min_I f_0)|B| \le \mu_0(B) \le \mu_1(m_K(B)) \le c|m_K(B)| \le (\min_I f_0)|B|.$$
Since $f_1<c$ a.e.\ on $J$, the bound $\mu_1(m_K(B))\le c|m_K(B)|$ is strict unless $|m_K(B)|=0$. Hence $\mu_0(B)=0$, and by inner regularity $d(x)<m_K(x)<u(x)$ for $\mu_0$-a.e.\ $x$.

We next show that $h_K'\ge\lambda_-$ a.e.\ on $I$. Since $f_0>0$, we have $d<m_K<u$ a.e.\ on $I$. Restrict the full measure set $A$ in the proof of Proposition~\ref{thm:mean} to the points where $d<m_K<u$, \eqref{eq:two-graph} holds and $h_K$ agrees with its Lipschitz version. Let $x<x'$ be two points of this set. If $x'$ is sufficiently close to $x$, then by continuity $m_K(x')$ lies between $d(x)$ and $u(x)$, and therefore $d(x')<u(x)$ and $d(x)<u(x')$. Neither of the supports of $\gamma^*_x$ and $\gamma^*_{x'}$ then lies entirely below the other, and $h_K(x')-h_K(x)\ge\lambda_-(x'-x)$ by \eqref{eq:overlap}. Letting $x'\downarrow x$ at the points $x$ where $h_K$ is differentiable, we obtain the claim.

Hence $m_K'=1+Kh_K'\ge1+K\lambda_->0$ a.e.\ on $I$, and $m_K$ is strictly increasing with a Lipschitz inverse. The density of $\zeta_K$ vanishes outside $[z^*,\bar z]:=[m_K(a),m_K(b)]$, and by Proposition~\ref{thm:mean},
$$f_{\zeta_K}(m_K(x))=\frac{f_0(x)}{m_K'(x)}\ge\frac{\min_If_0}{1+K\lambda_+}=c\quad\text{for a.e. }x\in I.$$
The law $\zeta_K$ is carried by $J$ and has the mean of $\mu_1$, because $\zeta_K\cv\mu_1$. This proves \textup{(D1)}, and the density inequalities in \textup{(D2)} hold since $0<f_1<c$ a.e.\ on $J$. It remains to show that $\ell<z^*$ and $\bar z<r$.

Since $\zeta_K$ and $\mu_1$ are probability measures with equal means,
$$\int_\ell^r (z-t)\bigl(f_1(z)-f_{\zeta_K}(z)\bigr)dz = 0\quad\text{for every }t\in\R.$$
For $t=\bar z$, the integrand is strictly positive a.e.\ on $(z^*,r)$, and the integral can therefore vanish only if $\ell<z^*$. For $t=z^*$, the integrand is strictly negative a.e.\ on $(\ell,\bar z)$, and the same argument yields $\bar z<r$.
\end{proof}

\setlength{\bibsep}{.33\baselineskip plus 1pt minus 1pt}


\begin{thebibliography}{99}
\raggedright

\bibitem{ACJ19}
A.~Alfonsi, J.~Corbetta and B.~Jourdain,
Sampling of probability measures in the convex order by Wasserstein projection,
\emph{Ann. Inst. Henri Poincar\'e Probab. Statist.} 56 (2020), 1706--1729.

\bibitem{BBHK20}
J.~Backhoff-Veraguas, M.~Beiglb\"ock, M.~Huesmann and S.~K\"allblad,
Martingale Benamou--Brenier: a probabilistic perspective,
\emph{Ann. Probab.} 48 (2020), 2258--2289.

\bibitem{BBP19}
J.~Backhoff-Veraguas, M.~Beiglb\"ock and G.~Pammer,
Existence, duality, and cyclical monotonicity for weak transport costs,
\emph{Calc. Var. Partial Differential Equations} 58 (2019), article 203.

\bibitem{BP22}
J.~Backhoff-Veraguas and G.~Pammer,
Stability of martingale optimal transport and weak optimal transport,
\emph{Ann. Appl. Probab.} 32 (2022), 721--752.

\bibitem{PIMOTI}
E.~Bayraktar, S.~Deng, D.~Huang and D.~Norgilas,
Price-impact Martingale optimal transport,
arXiv:2611.17247v1 (2026).

\bibitem{BDN23}
E.~Bayraktar, S.~Deng and D.~Norgilas,
Supermartingale Brenier's theorem with full-marginals constraint,
\emph{Front. Math. Finance} 2 (2023), 202--243.

\bibitem{BHP13}
M.~Beiglb\"ock, P.~Henry-Labord\`ere and F.~Penkner,
Model-independent bounds for option prices: a mass transport approach,
\emph{Finance Stoch.} 17 (2013), 477--501.

\bibitem{BHT17}
M.~Beiglb\"ock, P.~Henry-Labord\`ere and N.~Touzi,
Monotone martingale transport plans and Skorokhod embedding,
\emph{Stochastic Process. Appl.} 127 (2017), 3005--3013.

\bibitem{BHN22}
M.~Beiglb\"ock, D.~Hobson and D.~Norgilas,
The potential of the shadow measure,
\emph{Electron. Commun. Probab.} 27 (2022), 1--12.

\bibitem{BJ16}
M.~Beiglb\"ock and N.~Juillet,
On a problem of optimal transport under marginal martingale constraints,
\emph{Ann. Probab.} 44 (2016), 42--106.

\bibitem{BJ21}
M.~Beiglb\"ock and N.~Juillet,
Shadow couplings,
\emph{Trans. Amer. Math. Soc.} 374 (2021), 4973--5002.

\bibitem{BPRS25}
M.~Beiglb\"ock, G.~Pammer, L.~Riess and S.~Schrott,
The fundamental theorem of weak optimal transport,
arXiv:2501.16316v1 (2025).


\bibitem{GHLT14}
A.~Galichon, P.~Henry-Labord\`ere and N.~Touzi,
A stochastic control approach to no-arbitrage bounds given marginals, with an application to lookback options,
\emph{Ann. Appl. Probab.} 24 (2014), 312--336.

\bibitem{GJ18}
N.~Gozlan and N.~Juillet,
On a mixture of Brenier and Strassen theorems,
\emph{Proc. Lond. Math. Soc.} 120 (2020), 434--463.

\bibitem{GRST17}
N.~Gozlan, C.~Roberto, P.-M.~Samson and P.~Tetali,
Kantorovich duality for general transport costs and applications,
\emph{J. Funct. Anal.} 273 (2017), 3327--3405.

\bibitem{GNW26}
I.~Guo, S.~Nilsson and J.~Wiesel,
Dynamic characterization of barycentric optimal transport problems and their martingale relaxation,
\emph{Electron. Commun. Probab.} 31 (2026), 1--9.

\bibitem{HT16}
P.~Henry-Labord\`ere and N.~Touzi,
An explicit martingale version of the one-dimensional Brenier theorem,
\emph{Finance Stoch.} 20 (2016), 635--668.

\bibitem{HN19}
D.~Hobson and D.~Norgilas,
The left-curtain martingale coupling in the presence of atoms,
\emph{Ann. Appl. Probab.} 29 (2019), 1904--1928.

\bibitem{HN22}
D.~Hobson and D.~Norgilas,
A construction of the left-curtain coupling,
\emph{Electron. J. Probab.} 27 (2022), 1--46.


\bibitem{NS18}
M.~Nutz and F.~Stebegg,
Canonical supermartingale couplings,
\emph{Ann. Probab.} 46 (2018), 3351--3398.

\bibitem{Strassen1965}
V.~Strassen,
The existence of probability measures with given marginals,
\emph{Ann. Math. Statist.} 36 (1965), 423--439.

\end{thebibliography}
\end{document}